\documentclass[a4paper,12pt]{article}
\usepackage{xeCJK}
\usepackage{amsthm,amsmath,amssymb,mathtools}
\usepackage{mathrsfs}
\usepackage{extarrows}
\usepackage{geometry}
\usepackage{graphicx}
\usepackage{needspace}
\usepackage{color}
\usepackage{hyperref}
\hypersetup{colorlinks=true,linkcolor=blue,citecolor=blue,
filecolor=magenta,urlcolor=cyan,
pdftitle={Global classical solutions for arbitrarily large radial data of the compressible Navier-Stokes equations with optimal Bresch–Desjardins viscosities},
pdfauthor={Xiangdi Huang, Weili Meng},
pdfsubject={Uniform density bounds and exponential convergence in two and three dimensions}}
\newcommand{\divg}{\operatorname{div}}

\newcommand{\dd}{\,\mathrm{d}}

\newtheorem{theorem}{Theorem}[section]
\newtheorem{lemma}[theorem]{Lemma}

\newtheorem{proposition}[theorem]{Proposition}
\newtheorem{remark}[theorem]{Remark}
\newtheorem{corollary}[theorem]{Corollary}

\numberwithin{equation}{section}
\allowdisplaybreaks
\title{Global classical solutions for arbitrarily large radial data of the compressible Navier-Stokes equations with optimal Bresch–Desjardins viscosities}
\author{Xiangdi Huang$^{a}$, Weili Meng$^{a}$%
\thanks{E-mail addresses:
\href{mailto:xdhuang@amss.ac.cn}{xdhuang@amss.ac.cn} (X. Huang) and
\href{mailto:mengweili@amss.ac.cn}{mengweili@amss.ac.cn} (W. Meng).}\\[0.4em]
{\small $^{a}$ Institute of Mathematics, Academy of Mathematics and Systems Science,}\\
{\small Chinese Academy of Sciences, Beijing 100190, China}}
\date{}
\begin{document}
\maketitle

\begin{abstract}
We study the barotropic compressible Navier--Stokes equations in a disk
or a three-dimensional ball with the no-slip boundary condition.
The pressure is $P(\rho)=\rho^\gamma$, and the two density-dependent
viscosity coefficients satisfy the Bresch--Desjardins (BD) relation.
For power-law viscosities ${\mu(\rho)=\rho^\alpha}$ with $\alpha\leq1$, we establish
global existence and uniqueness of classical solutions for arbitrarily
large radial data with strictly positive initial density under the optimal
lower bound ${\alpha>(d-1)/d}$ required for coercivity of the viscous stress.
The result holds for $1/2<\alpha\leq1$ and any $\gamma>1$ in two dimensions
and for $2/3<\alpha\leq1$ and $1<\gamma\leq6\alpha-3$ in three dimensions.
In particular, our three-dimensional result removes the earlier restriction $\alpha>7-2\sqrt{10}$
arising in the standard estimate for a velocity moment of order greater
than the spatial dimension.
Beyond power laws, we obtain the same result for BD viscosities satisfying
either a concavity condition or a growth condition on $\mu$, allowing for
different growth rates near zero and at infinity.
We further prove that the density is uniformly bounded above and away
from zero and that the solution converges exponentially to the constant
state $(\bar\rho,0)$ in $W^{1,\infty}\times H^2$, where $\bar\rho$ is
the mean density.


\end{abstract}
\tableofcontents

\section{Introduction}
In this paper, we consider the Dirichlet problem for the barotropic
compressible Navier--Stokes equations in a ball
$B_R=\{x\in\mathbb R^d:|x|<R\}$, $d=2,3$. The density $\rho$ and
the velocity $u$ satisfy
\begin{subequations}\label{eq:model}
\begin{align}
 \rho_t+\divg(\rho u)&=0 &&\text{in }B_R\times(0,\infty),\label{eq:continuity}\\
 \rho(u_t+u\cdot\nabla u)+\nabla P(\rho)&=\divg S(\rho,u) &&\text{in }B_R\times(0,\infty),\label{eq:momentum}\\
 u&=0 &&\text{on }\partial B_R\times(0,\infty),\label{eq:wall}\\
 (\rho,u)|_{t=0}&=(\rho_0,u_0) &&\text{in }B_R .\label{eq:initial}
\end{align}
\end{subequations}
Here $P(\rho)=\rho^\gamma$ with $\gamma>1$. We assume that the two
viscosity coefficients in the stress tensor $S$ satisfy the
Bresch--Desjardins (BD) relation~\cite{bd04,bd}. In our notation,
\begin{equation}\label{eq:stress}
 \begin{aligned}
 S(\rho,u)&=\mu(\rho)Du+\lambda(\rho)(\divg u)I,\qquad
 Du=\tfrac12\big(\nabla u+(\nabla u)^{\mathsf T}\big),\\
 \lambda(s)&=s\mu'(s)-\mu(s).
 \end{aligned}
\end{equation}
We denote by $I$ the identity matrix and use the conventions
$(\nabla u)_{ij}=\partial_j u_i$ and
$A:B=\sum_{i,j=1}^d A_{ij}B_{ij}$.

We are concerned with the global existence and large-time behavior of
classical solutions for arbitrarily large spherically symmetric initial
data with strictly positive density. For such solutions, we have
$\rho=\rho(r,t)$ and $u=U(r,t)e_r$, where $r=|x|$
and $e_r=x/r$ for $r>0$. Then \eqref{eq:continuity} and
\eqref{eq:momentum} take the form
\begin{subequations}
\begin{align}
 \rho_t+(\rho U)_r+\frac{d-1}{r}\rho U&=0,\label{eq:radial-continuity}\\
 \rho(U_t+UU_r)+\partial_r P(\rho)
 &=\partial_r\!\left[\rho\mu'(\rho)\left(U_r+\frac{d-1}{r}U\right)\right]
   -(d-1)\frac{U}{r}\,\partial_r\mu(\rho).\label{eq:radial-momentum}
\end{align}
\end{subequations}
Radial regularity and the no-slip condition give
$\rho_r(0,t)=U(0,t)=U(R,t)=0$. By conservation of mass, the mean
density $\bar\rho=|B_R|^{-1}\int\rho_0\dd x$ is independent of time.
Here and below, spatial integrals without a specified domain are over $B_R$.

When both viscosity coefficients are constants, the local existence
and uniqueness of classical solutions away from vacuum were established
by Nash~\cite{nash} and Serrin~\cite{serrin}, respectively.
Under a compatibility condition on the initial data,
Cho--Kim~\cite{ck} extended the local existence result to the case
where the initial density may vanish. Matsumura--Nishida~\cite{mn}
proved that smooth solutions exist globally in time if the initial
data are sufficiently close to a constant state with positive density
in a suitable Sobolev norm. Hoff~\cite{hoff} considered discontinuous
initial data, and Danchin~\cite{danchin} established global
well-posedness in critical spaces.
Later, Huang--Li--Xin~\cite{hlx} and Li--Xin~\cite{lx19} established
the global existence and uniqueness of classical solutions to the
Cauchy problem in three and two dimensions, respectively, provided
that the initial energy is sufficiently small. In particular, the
initial density may have large oscillations and may vanish.

For arbitrarily large initial data, Lions~\cite{lions} proved the
global existence of finite-energy weak solutions in three dimensions
for $\gamma\geq9/5$. Feireisl--Novotn\'y--Petzeltov\'a~\cite{fnp}
relaxed the restriction on $\gamma$ to $\gamma>3/2$. Recently,
Hong--Peng--Zhu~\cite{hpz} obtained global weak solutions on
$\mathbb T^3$ for $\gamma>4/3$, and Liu--Zhang~\cite{lz} proved
global existence in $\mathbb R^3$ for $\gamma>9/8$ with finite
initial mass and energy. Under the assumption of spherical symmetry,
Jiang--Zhang~\cite{jz} obtained global weak solutions for any
$\gamma>1$ (see also \cite{jz03} for the axisymmetric case).
For spherically symmetric flows in a ball, Huang--Matsumura~\cite{hmat}
showed that a smooth solution can break
down in finite time only if the density becomes unbounded or approaches
zero near the origin. In fact, for certain values of $\gamma$,
Merle--Rapha\"el--Rodnianski--Szeftel~\cite{mrrs} constructed smooth
radial solutions in $\mathbb R^3$ whose density blows up at the origin
in finite time.

When $\mu$ is a positive constant and $\lambda(\rho)=\rho^\beta$,
Vaigant--Kazhikhov~\cite{vk} first established the global existence
of strong solutions in two dimensions for arbitrarily large initial
data with density bounded away from vacuum, provided that $\beta>3$.
For the periodic problem, Jiu--Wang--Xin~\cite{jwx14} allowed the
initial density to vanish, and
Huang--Li~\cite{hl16} further relaxed the restriction on $\beta$ to
$\beta>4/3$. For the Cauchy problem with vacuum at infinity, we refer
to Jiu--Wang--Xin~\cite{jwx13} and Huang--Li~\cite{hl22}.
Recently, Fan--Jiang--Li--L\"u~\cite{fjll} proved the global existence
and uniqueness of strong solutions to both problems for any $\beta>1$.
The case $\beta=1$ was treated by
Fan--Huang--Lei~\cite{fhl} for the periodic problem and by
Li--Liang--Ye~\cite{lly} for the Cauchy problem.

In bounded domains, the global existence and large-time behavior of
strong solutions subject to Navier-slip boundary conditions were
studied in \cite{fjll-slip,fll,flw}. For the Dirichlet problem in
a disk, Huang--Su--Yan--Yu~\cite{hsyy} proved the global existence of
radially symmetric strong solutions for $\beta>1$. They also proved
that these solutions converge to equilibrium as $t\to\infty$ when
$\max\{1,(\gamma+2)/4\}<\beta\leq\gamma$.
For flows with swirl, Huang--Meng~\cite{hm} subsequently obtained
both results for all $\beta\geq1$ and $\gamma>1$.

We now turn to the case where $\mu$ also depends on the density.
For the viscous shallow water equations, i.e., $\mu(\rho)=\rho$,
$\lambda(\rho)=0$ and $\gamma=2$, Bresch--Desjardins--Lin~\cite{bdl}
derived an additional entropy estimate. Bresch--Desjardins~\cite{bd04,bd}
later extended this estimate to more general viscosity coefficients
satisfying the algebraic relation in \eqref{eq:stress}.

\Needspace{3\baselineskip}
Mellet--Vasseur~\cite{mv} proved the stability of weak solutions by
improving the integrability of the velocity. Under spherical symmetry,
Guo--Jiu--Xin~\cite{gjx} established the global existence of weak
solutions for large initial data allowing vacuum. Without any symmetry
assumption, Vasseur--Yu~\cite{vy} and Li--Xin~\cite{lx15} independently
proved the global existence of weak solutions for $\mu(\rho)=\rho$
and $\lambda(\rho)=0$. For more general power laws
$\mu(\rho)=\rho^\alpha$, Li--Xin treated both symmetric and nonsymmetric
stress tensors in two dimensions and the nonsymmetric stress tensor in
three dimensions. Bresch--Vasseur--Yu~\cite{bvy} later obtained global
entropy-weak solutions on $\mathbb T^3$ for a class of nonlinear
viscosities with the symmetric stress tensor.

For large spherically symmetric initial data, Cao--Li--Zhu~\cite{clz}
proved the global existence of classical solutions in the exterior of
a ball for $\mu(\rho)=\rho$, allowing vacuum at infinity.
For the Dirichlet problem in a ball with $\mu(\rho)=\rho^\alpha$,
Zhang~\cite{xz} proved global existence of strong solutions when the
initial density is bounded away from zero. This result holds for
$4/5\leq\alpha<1$ and $\gamma>1$ in two dimensions, and
$7/8\leq\alpha<1$ and $1<\gamma<9\alpha-6$ in three dimensions.

For the Dirichlet problem in a disk, Huang--Meng--Zhang~\cite{hmz}
proved the global existence of classical solutions for $1/2<\alpha<1$
and $\gamma>1$. They also treated the case $\alpha=1$ and
$\gamma\geq3/2$, which includes the viscous Saint-Venant equations.
In three dimensions, they relaxed Zhang's restriction on
$\alpha$ to $0.686<\alpha<1$ under a suitable upper bound on $\gamma$.
They also obtained uniform upper and lower bounds on the density and
convergence to equilibrium for $0.689<\alpha<1$ and $1<\gamma<3\alpha-1$.
For a class of weak solutions with initial vacuum, they showed that
the vacuum disappears in finite time.

At about the same time, Chen--Zhang--Zhu~\cite{czz-linear} obtained
global regular solutions to the Cauchy problem for $\mu(\rho)=\rho$
in two and three dimensions, allowing vacuum at infinity. For the
same viscosity coefficients, Gu--Huang~\cite{gh} proved global
existence of classical solutions in a disk and in a three-dimensional
ball for the non-isentropic system with transported entropy.

For $0.67661<\alpha<1$ and $1<\gamma<6\alpha-3$, Lei~\cite{lei}
proved the global existence of classical solutions both in a
three-dimensional ball and in $\mathbb R^3$ with positive far-field
density. For the Cauchy problem with vacuum at infinity,
Chen--Zhang--Zhu~\cite{czz} extended their earlier result to
$\mu(\rho)=\rho^\alpha$ for a range of $\alpha<1$ in two and three
dimensions.

In a three-dimensional ball, Huang and B.~Li~\cite{hbl-ball} proved
global existence for certain $\alpha>1$ when the initial effective
velocity is nonnegative at the boundary. They also showed by example
that a negative value can lead to vacuum there in finite time.
For $7-2\sqrt{10}<\alpha\leq1$,
Lei--Liang~\cite{ll} obtained uniform upper and lower
bounds on the density and exponential convergence to equilibrium for
a range of $\gamma$ including $1<\gamma\leq6\alpha-3$. They also
proved that vacuum disappears in finite time for a class of weak
solutions in a ball and in the whole space. Huang and B.~Li~\cite{hbl-space}
subsequently proved global regularity in $\mathbb R^3$ for certain
$\alpha>1$ with vacuum at infinity.

In two dimensions, K.~Li~\cite{li} proved global existence and
convergence to equilibrium for radial strong solutions without swirl
in a disk and in the whole plane. The viscosity coefficients in this
work need not satisfy the BD relation. For flows with swirl in a
disk, Huang--Lei--Meng~\cite{hlm} established the global existence of
classical solutions and convergence to equilibrium for
$1/2<\alpha\leq1$ and $\gamma>1$.

As observed in \cite[Remark~2.2]{hmz}, in three dimensions the
condition $\mu+3\lambda\geq0$ requires only $\alpha\geq2/3$ for
$\mu(\rho)=\rho^\alpha$. The additional restriction
$\alpha>7-2\sqrt{10}$ arises in the usual estimate of the $p$-th
moment of the velocity for some $p>3$.
In this paper, we extend the global existence and exponential decay
results in a three-dimensional ball to the remaining range
$2/3<\alpha\leq7-2\sqrt{10}$ for $1<\gamma\leq6\alpha-3$.
Moreover, we prove that the density converges exponentially to its
mean value in $W^{1,\infty}$. Our results also apply to viscosity
coefficients for which $\mu$ has different growth rates near zero
and at infinity.

\subsection{Viscosity laws and main result}
We assume throughout that $\mu\in C^\infty(0,\infty)$,
$\mu(0+)=0$, and $\mu'(s)>0$ for $s>0$. Fix
$(d-1)/d<\alpha\leq1$ and suppose that, for some $c_0>0$,
\begin{equation}\label{eq:large-density-law}
 \mu'(s)\geq c_0 s^{\alpha-1}\qquad(s\geq1).
\end{equation}
Set $a(s)=s\mu'(s)/\mu(s)$ for $s>0$.
For $\mu(s)=s^\alpha$, this gives $a(s)=\alpha$ for all $s>0$.

In addition, we assume that $\mu$ satisfies at least one of the following two conditions.
\begin{enumerate}
\renewcommand{\theenumi}{(\Roman{enumi})}\renewcommand{\labelenumi}{\theenumi}
\item\label{hyp:concave} \emph{Concavity condition.}
Assume that $\alpha<1$, $\inf_{s>0}a(s)>(d-1)/d$
and, for some $c_1,\delta>0$,
\begin{equation}\label{eq:curvature}
 \mu'(s)\geq c_1 s^{\alpha-1}\quad(0<s<1),\qquad
 -s\mu''(s)\geq\delta\mu'(s)\quad(s>0).
\end{equation}
\item\label{hyp:moment} \emph{Growth condition.} Assume that
\begin{equation}\label{eq:ratio-bounds}
 \begin{aligned}
 \tfrac12 &<\inf_{s>0}a(s)\leq\sup_{s>0}a(s)<\infty &&(d=2),\\
 7-2\sqrt{10} &<\inf_{s>0}a(s)\leq\sup_{s>0}a(s)<7+2\sqrt{10} &&(d=3).
 \end{aligned}
\end{equation}
Assume also that $\lim_{s\downarrow0}a(s)$ exists and that
\begin{equation}\label{eq:potential}
 \int_0^1\frac{\mu'(s)}{s}\dd s=\infty .
\end{equation}
\end{enumerate}

We use $H^k=H^k(B_R)$ and $W^{k,p}=W^{k,p}(B_R)$, with the same
notation for scalar and vector fields. For a radial integrand $f$ we have
$\int f\dd x=|\mathbb S^{d-1}|\int_0^R f(r)r^{d-1}\dd r$.

\Needspace{14\baselineskip}
\begin{theorem}\label{thm:main}
Suppose that $\mu$ satisfies \eqref{eq:large-density-law} and at least one of the conditions \textup{\ref{hyp:concave}} and \textup{\ref{hyp:moment}}. Let $\gamma>1$ if $d=2$,
and $1<\gamma\leq6\alpha-3$ if $d=3$. Assume that the initial data
$(\rho_0,u_0)\in H^3\times H^3$ are radial, that
$\min_{\overline B_R}\rho_0>0$ and $u_0|_{\partial B_R}=0$, and
that they satisfy the compatibility condition
\begin{equation}\label{eq:compatibility}
 \rho_0^{-1}\big(\divg S(\rho_0,u_0)-\nabla P(\rho_0)\big)
              -u_0\cdot\nabla u_0\in H^1_0(B_R).
\end{equation}
Then \eqref{eq:model} admits a unique global classical solution with $(\rho,u)\in C([0,T];H^3\times H^3)$ for each $T<\infty$.
Moreover, there exist $c,C,\omega>0$, depending only on the initial
data, the domain and the constitutive laws, such that for all $t\geq0$,
\begin{equation}\label{eq:conclusion}
 \begin{aligned}
 &c\leq\rho(x,t)\leq C\qquad(x\in\overline B_R),\\
 &\|\rho(t)-\bar\rho\|_{W^{1,\infty}}+\|u(t)\|_{H^2}\leq C e^{-\omega t}.
 \end{aligned}
\end{equation}
\end{theorem}

\begin{remark}\label{rmk:cauchy}
In a forthcoming paper, we will introduce some new weighted methods to
study the Cauchy problem with degenerate viscosity. See~\cite{hm-cauchy}.
\end{remark}

\begin{remark}[Power-law viscosities]\label{rmk:power}
For the power law $\mu(s)=s^\alpha$, we apply Theorem~\ref{thm:main}
under \textup{\ref{hyp:concave}} for $\alpha<1$ and under
\textup{\ref{hyp:moment}} for $\alpha=1$. This gives
\[
 \begin{aligned}
 d=2:\quad &\tfrac12<\alpha\leq1, & &\gamma>1,\\
 d=3:\quad &\tfrac23<\alpha\leq1, & &1<\gamma\leq6\alpha-3 .
 \end{aligned}
\]
Since $\lambda(s)+\mu(s)/d=(\alpha-(d-1)/d)s^\alpha$,
nonnegative viscous dissipation requires $\alpha\geq(d-1)/d$.
The lower bound on $\alpha$ is therefore optimal up to the endpoint,
where the coercivity constant in \eqref{eq:stress-coercive} vanishes.
\end{remark}

\begin{remark}[Comparison of the two viscosity conditions]\label{rmk:comparison}
A viscosity law can satisfy both conditions, or just one of them.

\smallskip
\noindent\textup{(a) Both conditions.} In three dimensions, take
$\mu(s)=s^\alpha$ with $7-2\sqrt{10}<\alpha<1$. Condition
\textup{\ref{hyp:concave}} holds since $-s\mu''=(1-\alpha)\mu'$.
For \textup{\ref{hyp:moment}}, the ratio $a(s)$ is the constant $\alpha$
and $\int_0^1\frac{\mu'(s)}{s}\dd s=\alpha\int_0^1s^{\alpha-2}\dd s=\infty$.

\smallskip
\noindent\textup{(b) Condition \ref{hyp:concave} alone.} In three
dimensions, take $\mu(s)=b_1s^\beta+b_2s^\alpha$ with $b_1,b_2>0$,
$2/3<\beta\leq7-2\sqrt{10}$ and $\beta<\alpha<1$. For every $s>0$,
\[
 a(s)=\beta+(\alpha-\beta)\frac{b_2s^\alpha}{b_1s^\beta+b_2s^\alpha},
 \qquad \mu'(s)\geq \alpha b_2s^{\alpha-1},\qquad
 -s\mu''(s)\geq(1-\alpha)\mu'(s).
\]
In particular, $\inf_{s>0}a(s)=\lim_{s\downarrow0}a(s)=\beta>2/3$.
Together with the two derivative bounds, this gives \textup{\ref{hyp:concave}}.
Condition \textup{\ref{hyp:moment}} fails because it requires
$\inf_{s>0}a(s)>7-2\sqrt{10}$.

\smallskip
\noindent\textup{(c) Condition \ref{hyp:moment} alone.} Let
$L(s)=1+\log(1+1/s)$ and $\mu(s)=s/L(s)$. Then
\[
 \mu'(s)=\frac{1}{L(s)}+\frac{1}{(1+s)L(s)^2},\qquad
 a(s)=1+\frac{1}{(1+s)L(s)}.
\]
We have $1<a(s)<2$ and $a(s)\to1$ as $s\downarrow0$, so the bounds
in \eqref{eq:ratio-bounds} hold in both dimensions. For $s\geq1$,
$\mu'(s)\geq1/(1+\log 2)$, which gives \eqref{eq:large-density-law}
with $\alpha=1$. Near zero, $\mu'(s)/s\sim1/[s\log(1/s)]$, whose
integral diverges. This verifies \textup{\ref{hyp:moment}}.
Condition \textup{\ref{hyp:concave}} would require
$\mu'(s)\geq c_1s^{\alpha-1}$ with $\alpha<1$ near zero, whereas
for this law $\mu'(s)\to0$.
\end{remark}

\subsection{Main ideas of the proof}
The key to global existence is to obtain uniform bounds
$0<\rho_*\leq\rho\leq\rho^*$. We outline the proof for $d=3$.
Previous works~\cite{czz,gh,hmz,lei,ll,xz} bounded the density from above
by estimating the $p$-th moments of the velocity and the effective velocity
for some $p>3$. In our notation, this estimate reads
\[
 \int\rho\bigl(|U|^p+|V|^p\bigr)\dd x\leq C,\qquad
 V=U+\frac{\mu'(\rho)}{\rho}\rho_r.
\]

\emph{Upper bound under the concavity condition \textup{\ref{hyp:concave}}.}
For $\mu(\rho)=\rho^\alpha$, testing the momentum equation with
$|u|^{p-2}u$ gives a positive definite quadratic form in $U_r$ and $U/r$
for some $p>3$ only if $\alpha>7-2\sqrt{10}$ (see \eqref{eq:form-positive}
and \cite[Remark~2.2]{czz}). Condition \textup{\ref{hyp:concave}},
however, covers the full range $2/3<\alpha<1$ by Remark~\ref{rmk:power}.

We first bound the $q$-th moments of $U$ and $V$ for some $2<q<3$.
Using these bounds, the concavity of $\mu$ and the mass comparison
in \cite[Sect.~5]{hlm}, we obtain uniform lower bounds for $U$ and $V$.
The key to removing the restriction $\alpha>7-2\sqrt{10}$ is to introduce
the radial weight $r^{2-\ell}$ in the estimate for $U_+$. With the multiplier
$r^{2-\ell}U_+^{\ell-1}e_r$, the viscous term remains coercive even
for $\ell$ slightly above three (see \eqref{eq:weighted-stress}).
The dissipation for $U_+$ controls the source term in the moment
estimate for $V_+$. We first take $\ell=5/2$ to improve the density
bound near the origin. This enables us to control the pressure term
for some $\ell=p>3$. The resulting $p$-th moment estimates yield
$\rho\leq\rho^*$ by \eqref{eq:in-annulus}.

\emph{Upper bound under the growth condition \textup{\ref{hyp:moment}}.}
The argument for power-law viscosities extends to this case.
By \eqref{eq:ratio-bounds}, the usual multiplier $|u|^{p-2}u$ gives
a coercive estimate for some $p>3$. The dissipation for $U$ controls
the $p$-th moment of $V$ through \eqref{eq:v-moment-test}.
Radial integration of $\mu'(\rho)\rho_r=\rho(V-U)$ then gives
$\rho\leq\rho^*$.

\emph{Lower bound under both conditions.}
Given the upper bound for $\rho$, it is sufficient (though not necessary)
to bound $V$ in $L^\infty$ on each finite time interval.
Under \textup{\ref{hyp:concave}}, we integrate
\eqref{eq:V} along particle paths, using the lower bounds for $U$ and $V$
and the bounded radial displacement of each particle.
Under \textup{\ref{hyp:moment}}, we combine higher velocity moments with
a radial energy estimate to control the contribution of $U$ in
\eqref{eq:V} along particle paths.

We apply \eqref{eq:volmass} to two concentric balls and subtract the
resulting equations to obtain an equation for the mass in the shell
between them. The bound on $V$ controls the transport terms at both
radii. By the comparison principle, the mass of each shell is at least
$c_T$ times its volume (Lemma~\ref{lem:lower}). Thus the average density
is at least $c_T>0$ even in arbitrarily thin shells. Letting the shell
thickness tend to zero gives $\rho\geq c_T$.
For large times, energy dissipation and the uniform $W^{1,p}$ bound
for $\rho$ yield $\rho\geq\bar\rho/2$.

\section{Energy, BD entropy and velocity moments}\label{sec:energy}

We obtain the following local result by adapting the positive-density argument of
Zhang and Zhao~\cite[Theorem~1.2]{zz} to the coefficients in \eqref{eq:stress}. For radial solutions with power-law
viscosities, see also Huang--Meng--Zhang~\cite[Lemma~3.1]{hmz}.

\begin{lemma}[Local existence of classical solutions]\label{lem:local}
Let $d=2$ or $3$, $\gamma>1$, and let the viscosity coefficients be as in
Theorem~\ref{thm:main}. Assume that the radial initial data satisfy
$(\rho_0,u_0)\in H^3\times(H^3\cap H^1_0)$ and the compatibility
condition \eqref{eq:compatibility}. If $\min_{\overline B_R}\rho_0>0$,
then there exists $T_0>0$ such that \eqref{eq:model} admits a unique
radial classical solution $(\rho,u)$ on $[0,T_0]$ with
$\rho(x,t)\geq \tfrac12\min_{\overline B_R}\rho_0$ on $\overline B_R\times[0,T_0]$. Moreover,
\[
 \begin{aligned}
 &\rho\in C([0,T_0];H^3),\qquad \rho_t\in C([0,T_0];H^2),\\
 &u\in C([0,T_0];H^3\cap H^1_0)\cap L^2(0,T_0;H^4),\\
 &u_t\in L^\infty(0,T_0;H^1_0)\cap L^2(0,T_0;H^2),\qquad
 u_{tt}\in L^2(0,T_0;L^2).
 \end{aligned}
\]
For each $0<\tau<T_0$ we also have
\[
 u_t\in L^\infty(\tau,T_0;H^2),\qquad
 u_{tt}\in L^\infty(\tau,T_0;L^2)\cap L^2(\tau,T_0;H^1).
\]
\end{lemma}

Let $T^*$ be the maximal existence time of the solution in
Lemma~\ref{lem:local}, and fix $0<T<T^*$. We write
$\|f\|_p=\|f\|_{L^p(B_R)}$. When the argument of $P$, $\mu$, or their
derivatives is omitted, it is understood to be $\rho$.
Unless a time dependence is indicated,
constants in the estimates below are independent of $T$ and of the
minimum of $\rho$ on $\overline B_R\times[0,T]$.

\subsection{Energy and the weighted density bound}

Define the effective radial velocity by
\begin{equation}\label{eq:effective-def}
 V=U+\frac{\mu'(\rho)}{\rho}\rho_r .
\end{equation}
With $D_t=\partial_t+u\cdot\nabla$ and $\divg u=U_r+(d-1)U/r$,
the velocities $V$ and $U$ satisfy, for $0<r<R$,
\begin{align}
 D_t V&=-\frac{\partial_r P(\rho)}{\rho}
       =\frac{P'(\rho)}{\mu'(\rho)}(U-V),\label{eq:V}\\
 D_t U&=\mu'(\rho)\left(U_{rr}+\frac{d-1}{r}U_r-\frac{d-1}{r^2}U\right)
 +(V-U)\left[U_r+\frac{\rho \mu''(\rho)}{\mu'(\rho)}\divg u-\frac{P'(\rho)}{\mu'(\rho)}\right].
 \label{eq:U}
\end{align}
The derivation is given in Appendix~\ref{app:radial-velocities}.
Radial regularity gives $U(0,t)=V(0,t)=0$.
We write $U_0=U(\cdot,0)$ and $V_0=V(\cdot,0)$.

To obtain the energy and BD entropy estimates, we introduce the following notation.
\begin{equation}\label{eq:relative-dissipation}
 \Pi(s)=\frac{s^\gamma-\bar\rho^\gamma-\gamma\bar\rho^{\gamma-1}(s-\bar\rho)}{\gamma-1},
 \qquad D(t)=\int\!\left[S:\nabla u+\frac{P'(\rho)\mu'(\rho)}{\rho}|\nabla\rho|^2\right]\dd x .
\end{equation}

\begin{lemma}[Energy and BD entropy estimates]\label{lem:energy-bd}
Under the hypotheses of Theorem~\ref{thm:main}, for every $0<T<T^*$,
\[
 \sup_{0\leq t\leq T}\int\!\left[\rho |U|^2+\rho |V|^2+\rho^\gamma\right]\dd x
 +\int_0^T D(t)\dd t \leq C ,
\]
where $C$ is independent of $T$.
\end{lemma}
\begin{proof}
Multiplying \eqref{eq:continuity} by a smooth scalar $f=f(x,t)$, integrating in space and using \eqref{eq:wall}, we obtain
\begin{equation}\label{eq:mass-test}
 \frac{\mathrm d}{\mathrm dt}\int\rho f\dd x=\int\rho D_t f\dd x.
\end{equation}
Multiplying the continuity equation \eqref{eq:continuity} by $\Pi'(\rho)$
and using $\rho\Pi'(\rho)-\Pi(\rho)=P(\rho)-P(\bar\rho)$, we obtain
\[
 \partial_t\Pi(\rho)+\divg\!\big(\Pi(\rho)u\big)
 +\big(P(\rho)-P(\bar\rho)\big)\divg u=0.
\]
Integrating over $B_R$ and using $u=0$ on $\partial B_R$ to integrate
the pressure term by parts, we find
\[
 \frac{\mathrm d}{\mathrm dt}\int\Pi(\rho)\dd x
 =-\int(P(\rho)-P(\bar\rho))\divg u\dd x=\int U P_r\dd x,
 \qquad P_r=P'(\rho)\rho_r .
\]
Taking the scalar product of \eqref{eq:momentum} with $u$ and multiplying \eqref{eq:V} by $\rho V$, we integrate both equations in space. Applying \eqref{eq:mass-test} to $U^2/2$ and $V^2/2$, respectively, and substituting $VP_r=UP_r+(P'\mu'/\rho)|\rho_r|^2$ from \eqref{eq:effective-def}, we obtain the physical energy and BD entropy identities
\begin{align}
 \frac{\mathrm d}{\mathrm dt}\int\!\big[\tfrac12\rho U^2+\Pi(\rho)\big]\dd x
   &=-\int S:\nabla u\dd x,\label{eq:physical-energy}\\
 \frac{\mathrm d}{\mathrm dt}\int\!\big[\tfrac12\rho V^2+\Pi(\rho)\big]\dd x
   &=-\int\frac{P'(\rho)\mu'(\rho)}{\rho}|\nabla\rho|^2\dd x .\notag
\end{align}
Adding the two identities and recalling \eqref{eq:relative-dissipation}, we have
\begin{equation}\label{eq:energy}
 \frac{\mathrm d}{\mathrm dt}\int\!\big[\tfrac12\rho(U^2+V^2)+2\Pi(\rho)\big]\dd x+D(t)=0 .
\end{equation}
For a radial field $f e_r$ with $r>0$, we have
\begin{equation}\label{eq:radial-gradient}
 \nabla(f e_r)=f_r\,e_r\otimes e_r+\frac{f}{r}(I-e_r\otimes e_r).
\end{equation}
Taking $f=U$ gives $Du=\nabla u$ and $|\nabla u|^2=U_r^2+(d-1)U^2/r^2$.
By \eqref{eq:stress}, $\lambda(\rho)=\mu(\rho)(a(\rho)-1)$.
If $a(\rho)\geq1$, then $\lambda(\rho)|\divg u|^2\geq0$.
If $a(\rho)<1$, then $|\divg u|^2\leq d|\nabla u|^2$ gives
$\lambda(\rho)|\divg u|^2\geq d\lambda(\rho)|\nabla u|^2$. Hence
\begin{align}
 S:\nabla u
 &=\mu(\rho)\big[|\nabla u|^2+(a(\rho)-1)|\divg u|^2\big]\notag\\
 &\geq \mu(\rho)\min\{1,\,1+d(a(\rho)-1)\}|\nabla u|^2
 \geq c\,\mu(\rho)\big[U_r^2+(d-1)U^2/r^2\big],\label{eq:stress-coercive}
\end{align}
where $c=\min\{1,\,d\inf_{s>0}a(s)-(d-1)\}>0$. In particular $D(t)\geq0$. Equation \eqref{eq:mass-test} with $f=1$ implies
$\int\rho^\gamma\dd x=(\gamma-1)\int\Pi(\rho)\dd x+|B_R|\bar\rho^\gamma$.
Integrating \eqref{eq:energy} from $0$ to $t\leq T$ gives the desired estimate.
\end{proof}

\begin{lemma}[Weighted density bound near the center]\label{lem:weighted-density}
Let the hypotheses of Theorem~\ref{thm:main} hold. Then, for every $0<T<T^*$,
\begin{equation}\label{eq:basic}
 \sup_{0\leq t\leq T}\int
 \big|\nabla(\max\{1,\rho\}^{\alpha-1/2})\big|^2\dd x\leq C .
\end{equation}
In particular,
\begin{equation}\label{eq:rough}
 \begin{aligned}
 \sup_{0\leq t\leq T}\sup_{0<r\leq R}
      \frac{\rho(r,t)^{2\alpha-1}}{1+\log(R/r)}&\leq C &&(d=2),\\
 \sup_{0\leq t\leq T}\sup_{0<r\leq R} r\,\rho(r,t)^{2\alpha-1}&\leq C &&(d=3).
 \end{aligned}
\end{equation}
In both dimensions $\sup_{0\leq t\leq T}\|r^2\rho^{\gamma+1-2\alpha}\|_\infty\leq C$, with $C$ independent of $T$.
\end{lemma}
\begin{proof}
Set $f=\max\{1,\rho\}^{\alpha-1/2}$. On $\{\rho\geq1\}$, substituting \eqref{eq:effective-def} and using \eqref{eq:large-density-law} yield
$\rho^{\alpha-3/2}|\rho_r|\leq C\rho^{1/2}|V-U|$. Lemma~\ref{lem:energy-bd} therefore yields
\[
 \int|\nabla f|^2\dd x\leq C\int\rho|V-U|^2\dd x
 \leq C\int\rho(U^2+V^2)\dd x\leq C .
\]
Fix $t\in[0,T]$. By mass conservation, the annulus $R/2\leq r\leq R$ contains a point $r_*$ with
$\rho(r_*,t)\leq |B_R\setminus B_{R/2}|^{-1}\int\rho_0\dd x$.
Integrating $f_r$ between $r_*$ and $r$, applying Cauchy--Schwarz with the weight $z^{d-1}$, and using \eqref{eq:basic}, we obtain
\begin{align*}
 |f(r,t)-f(r_*,t)|^2
 &\leq\int_0^R |f_r(z,t)|^2 z^{d-1}\dd z\,
       \left|\int_r^{r_*} z^{1-d}\dd z\right|\\
 &\leq
 \begin{cases}
 C(1+\log(R/r)),&d=2,\\
 C/r,&d=3 .
 \end{cases}
\end{align*}
Since $f(r_*,t)\leq C$ and $\rho^{2\alpha-1}\leq f^2$, this proves \eqref{eq:rough}.
If $d=3$, the hypothesis $\gamma\leq6\alpha-3$ implies $0<\gamma+1-2\alpha\leq2(2\alpha-1)$, so
$r^2\rho^{\gamma+1-2\alpha}\leq r^2(1+\rho^{2(2\alpha-1)})\leq C$.
For $d=2$, \eqref{eq:rough} gives the bound since
$\sup_{0<r\leq R}r^2(1+\log(R/r))^{(\gamma+1-2\alpha)/(2\alpha-1)}<\infty$.
\end{proof}

\subsection{A differential inequality for the velocity moments}\label{subsec:moment-inequality}

Let $I_a=[\inf_{s>0}a(s),\sup_{s>0}a(s)]$. Under the hypotheses of
Theorem~\ref{thm:main}, this is a compact subinterval of $((d-1)/d,\infty)$.
For every $\varepsilon>0$ we also have
\begin{equation}\label{eq:mp-range}
 c\,\frac{\mu(s)}{s}\leq\mu'(s)\leq C\,\frac{\mu(s)}{s}\quad(s>0),\qquad
 \mu'(s)\geq
 \begin{cases}
 c_\varepsilon s^\varepsilon,&0<s\leq1,\\
 c s^{\alpha-1},&s\geq1.
 \end{cases}
\end{equation}

The comparison with $\mu(s)/s$ follows from $\mu'(s)=a(s)\mu(s)/s$ and
the bounds on $I_a$. The lower bound for $s\geq1$ holds by assumption.
For $0<s\leq1$, the proofs under conditions \textup{\ref{hyp:concave}} and
\textup{\ref{hyp:moment}} are given at the start of Sections~\ref{subsec:lower-velocity}
and~\ref{subsec:moment-above-dimension}, respectively.

The quadratic form in $U_r$ and $U/r$ arising from the viscous stress
is uniformly positive definite at $q=2$ by \eqref{eq:stress-coercive}.
The condition on $q$ in the following lemma ensures that it remains so.

\begin{lemma}[Differential inequality for the velocity moments]\label{lem:moment-inequality}
Assume the hypotheses of Theorem~\ref{thm:main}. Let $2<q\leq4$ satisfy
\begin{equation}\label{eq:form-positive}
 4a[1+(d-1)(a-1)]>(d-1)(a-1)^2\frac{q^2}{q-1}
 \qquad (a\in I_a).
\end{equation}
Then there exist constants $\eta,c,C>0$, depending on $q$ and the data
of the theorem, such that for $0<t<T^*$ the moment
$E_q(t)=\int\rho(|U|^q+\eta|V|^q)\dd x$ satisfies
\begin{equation}\label{eq:moment}
 E_q'+c\int\!\left(\mu|U|^{q-2}|\nabla u|^2+\frac{\rho P'}{\mu'}|V|^q\right)\dd x
 \leq C\left(1+\|r^2\rho^{2-2\alpha+q(\gamma-1)/2}\|_\infty\right)D(t).
\end{equation}
\end{lemma}
\begin{proof}
Testing the momentum equation \eqref{eq:momentum} with $|u|^{q-2}u$ and using \eqref{eq:mass-test} and \eqref{eq:wall}, we obtain
\begin{equation}\label{eq:u-moment-test}
 \frac1q\frac{\mathrm d}{\mathrm dt}\int\rho|U|^q\dd x
 +\int S:\nabla(|u|^{q-2}u)\dd x
 =-\int P_r|U|^{q-2}U\dd x .
\end{equation}
By \eqref{eq:stress} and \eqref{eq:radial-gradient} with $f=U$ and $f=|U|^{q-2}U$,
\begin{equation}\label{eq:form}
\begin{aligned}
 S:\nabla(|u|^{q-2}u)
 =\mu|U|^{q-2}\bigg[&(q-1)a U_r^2+(d-1)q(a-1)U_r\frac Ur\\
 &+(d-1)\big[1+(d-1)(a-1)\big]\frac{U^2}{r^2}\bigg].
\end{aligned}
\end{equation}
By \eqref{eq:form-positive}, the quadratic form in brackets in \eqref{eq:form}
is positive definite for each $a\in I_a$. Since its coefficients depend
continuously on $a$ and $I_a$ is compact, the form is bounded below by
$c_q\big(U_r^2+(d-1)U^2/r^2\big)=c_q|\nabla u|^2$ with $c_q>0$ independent
of $a$. Integrating gives
\begin{equation}\label{eq:p-viscous-lower}
 \int S:\nabla(|u|^{q-2}u)\dd x\geq c_q\int \mu|U|^{q-2}|\nabla u|^2\dd x.
\end{equation}

To estimate the pressure integral in \eqref{eq:u-moment-test}, set $Z=|U|/\rho^{(\gamma-1)/2}$. Let $\chi\in C^\infty([0,\infty))$ satisfy $0\leq\chi\leq1$, $\chi=0$ on $[0,1]$ and $\chi=1$ on $[2,\infty)$. Splitting the integral with $1-\chi(Z)$ and $\chi(Z)$ and integrating the second part by parts, we obtain from \eqref{eq:wall}
\begin{align}
 -\int P_r|U|^{q-2}U\dd x
 ={}&-\int (1-\chi(Z))P_r|U|^{q-2}U\dd x\notag\\
 &+\int\chi(Z)P|U|^{q-2}\big[(q-1)U_r+(d-1)U/r\big]\dd x\notag\\
 &+\int P\chi'(Z) Z_r |U|^{q-2}U\dd x .\label{eq:pressure-split}
\end{align}
On $1\leq Z\leq2$ one has $|Z_r|\leq C(|U_r|/|U|+|\rho_r|/\rho)$. Using $P/\rho=P'/\gamma$ to estimate the last integral in \eqref{eq:pressure-split}, we obtain
\[
 \left|\int P_r |U|^{q-2}U\dd x\right|\leq C\int_{Z\leq2} P'|\rho_r||U|^{q-1}\dd x
 +C\int_{Z\geq1} P|U|^{q-2}(|U_r|+|U|/r)\dd x .
\]
On $Z\leq2$ one has $|U|^{q-2}\leq C\rho^{(q-2)(\gamma-1)/2}$. Applying Young's inequality with $\delta>0$ to the first integrand and using \eqref{eq:mp-range}, we obtain
\begin{align*}
 P'|\rho_r||U|^{q-1}
 &\leq \delta \mu|U|^q/r^2+
 C_\delta\frac{r^2(P')^2}{\mu}|U|^{q-2}|\rho_r|^2\\
 &\leq \delta \mu|U|^q/r^2+
 C_\delta r^2\left(\frac{\rho}{\mu}\right)^2\rho^{q(\gamma-1)/2}
            \frac{P'\mu'}{\rho}|\rho_r|^2 .
\end{align*}
On $Z\geq1$ we instead have
\[
 P|U|^{q-2}(|U_r|+|U|/r)
 \leq \delta\mu|U|^{q-2}|\nabla u|^2+C_\delta\frac{P^2}{\mu}|U|^{q-2}.
\]
Since $q\leq4$ and $|U|\geq\rho^{(\gamma-1)/2}$ on this set, we have
\[
 \frac{P^2}{\mu}|U|^{q-2}
 =r^2\left(\frac{\rho}{\mu}\right)^2\rho^{2(\gamma-1)}|U|^{q-4}\,
                   \mu\frac{|U|^2}{r^2}
 \leq r^2\left(\frac{\rho}{\mu}\right)^2\rho^{q(\gamma-1)/2}\,
                   \mu\frac{|U|^2}{r^2}.
\]
On $Z\leq2$, the factor $(P'\mu'/\rho)|\rho_r|^2$ is the density term in $D(t)$ by \eqref{eq:relative-dissipation}. On $Z\geq1$, \eqref{eq:stress-coercive} gives $\mu |U|^2/r^2\leq C S:\nabla u$. The two integrals multiplying $C_\delta$ in the Young estimates thus satisfy
\[
\begin{aligned}
 &\int_{Z\leq2}\frac{r^2(P')^2}{\mu}|U|^{q-2}|\rho_r|^2\dd x
  +\int_{Z\geq1}\frac{P^2}{\mu}|U|^{q-2}\dd x\\
 &\qquad\leq C\big\|r^2(\rho/\mu)^2\rho^{q(\gamma-1)/2}\big\|_\infty D(t).
\end{aligned}
\]
For the weight in this pressure estimate, \eqref{eq:mp-range} with $0<2\varepsilon<\gamma-1$ gives
\begin{equation}\label{eq:pressure-weight}
 r^2(\rho/\mu)^2\rho^{q(\gamma-1)/2}
 \leq C
 \begin{cases}
 r^2\rho^{q(\gamma-1)/2-2\varepsilon},&\rho\leq1,\\
 r^2\rho^{2-2\alpha+q(\gamma-1)/2},&\rho\geq1.
 \end{cases}
\end{equation}

Since $q(\gamma-1)/2-2\varepsilon>0$, the weight in \eqref{eq:pressure-weight}
is bounded on $\{\rho\leq1\}$. Substituting the pressure estimate into
\eqref{eq:u-moment-test} and choosing $\delta$ small enough to absorb the
terms proportional to $\delta$ into half the dissipation in
\eqref{eq:p-viscous-lower}, we obtain
\begin{equation}\label{eq:u-moment-bound}
 \frac1q\frac{\mathrm d}{\mathrm dt}\int\rho|U|^q\dd x
 +\frac{c_q}{2}\int\mu|U|^{q-2}|\nabla u|^2\dd x
 \leq C_q\left(1+\|r^2\rho^{2-2\alpha+q(\gamma-1)/2}\|_\infty\right)D(t).
\end{equation}

For the effective velocity, testing \eqref{eq:V} with $\rho |V|^{q-2}V$ and using \eqref{eq:mass-test} and Young's inequality yields
\begin{equation}\label{eq:v-moment-test}
 \frac1q\frac{\mathrm d}{\mathrm dt}\int\rho|V|^q\dd x
 +\frac12\int\frac{\rho P'}{\mu'}|V|^q\dd x
 \leq C_q\int\frac{\rho P'}{\mu'}|U|^q\dd x .
\end{equation}
To estimate the right-hand side of \eqref{eq:v-moment-test}, use $P'(\rho)=\gamma\rho^{\gamma-1}$ and $a(\rho)=\rho\mu'(\rho)/\mu(\rho)\geq c>0$. Applying the same bounds for $\rho/\mu$ as in \eqref{eq:pressure-weight}, we obtain
\[
 \frac{r^2\rho P'}{\mu\mu'}
 =\frac{\gamma}{a(\rho)}\,r^2(\rho/\mu)^2\rho^{\gamma-1}
 \leq C
 \begin{cases}
 r^2\rho^{\gamma-1-2\varepsilon},&\rho\leq1,\\
 r^2\rho^{\gamma+1-2\alpha},&\rho\geq1.
 \end{cases}
\]
For $\rho\leq1$, $\gamma-1-2\varepsilon>0$ gives $r^2\rho^{\gamma-1-2\varepsilon}\leq R^2$. For $\rho\geq1$, the uniform bound follows from Lemma~\ref{lem:weighted-density}. Thus, using $(d-1)U^2/r^2\leq |\nabla u|^2$, we obtain
\[
 \int\frac{\rho P'}{\mu'}|U|^q\dd x
 =\int\frac{r^2\rho P'}{\mu\mu'}\,\mu\frac{|U|^q}{r^2}\dd x
 \leq C\int\mu |U|^{q-2}|\nabla u|^2\dd x .
\]

Multiply \eqref{eq:v-moment-test} by $\eta>0$ and add it to
\eqref{eq:u-moment-bound}. By the preceding estimate, we can choose $\eta$
so that the term containing $|U|^q$ on the right is bounded by
$\frac{c_q}{4}\int\mu|U|^{q-2}|\nabla u|^2\dd x$.
Absorbing this term and multiplying by $q$ gives \eqref{eq:moment}.
\end{proof}

\section{Density and velocity estimates under condition (I)}\label{sec:curvature}

Throughout this section we assume \textup{\ref{hyp:concave}}. We first
estimate a velocity moment of order $p\in(2,3)$. In three dimensions the
resulting density bound allows us to compare the mass inside concentric
balls and obtain a lower bound on $U$. We then estimate a moment of order
greater than three by testing with the positive part of the velocity.

\subsection{A first velocity moment and lower bounds for the velocities}\label{subsec:lower-velocity}

Since $\mu''<0$ by \eqref{eq:curvature}, $s\mu'(s)\leq\int_0^s\mu'(z)\dd z=\mu(s)$.
Thus $(d-1)/d<\inf a\leq a(s)\leq1$. For $0<s\leq1$, \eqref{eq:curvature}
and $\alpha<1$ give $\mu'(s)\geq c_1s^{\alpha-1}\geq c_1s^\varepsilon$ for every
$\varepsilon>0$. This verifies \eqref{eq:mp-range}. Combining the bound
$\mu'(s)\geq c_1s^{\alpha-1}$ with \eqref{eq:large-density-law} and integrating, we obtain
\begin{equation}\label{eq:sublinear-law}
 \mu'(s)\geq c_*s^{\alpha-1},\qquad
 \mu(s)\geq(c_*/\alpha)s^\alpha,\qquad
 0<\frac{P'(s)}{\mu'(s)}\leq C s^{\gamma-\alpha}
 \qquad(s>0).
\end{equation}

We next estimate the $p$-th moments of the velocity $U$ and the effective
velocity $V$ for some $p>2$.

\begin{lemma}[A first velocity moment and a density bound]\label{lem:first-moment}
Assume condition \textup{\ref{hyp:concave}} of Theorem~\ref{thm:main}.
For some $p\in(2,3)$, there exists $C>0$ such that
\[
 \sup_{0\leq t<T^*}\int\rho(|U|^p+|V|^p)\dd x\leq C .
\]
If $d=2$, then $\sup_{0\leq t<T^*}\|\rho(t)\|_{W^{1,p}}\leq C$.
If $d=3$, then for $0<r\leq R$ and $0\leq t<T^*$,
\begin{equation}\label{eq:gain}
 \rho(r,t)\leq C r^{-\sigma},\qquad
 \sigma=\frac{3-p}{1-p(1-\alpha)}<\frac{1}{2\alpha-1}.
\end{equation}
\end{lemma}
\begin{proof}
By continuity, we may choose $p\in(2,3)$ sufficiently close to $2$ so that
\eqref{eq:form-positive} holds with $q=p$ and $\alpha-1+1/p>0$.
The identity $\mu'(\rho)\rho_r=\rho(V-U)$ and the lower bound
$\mu'(s)\geq cs^{\alpha-1}$ for $s\geq1$ give
\[
 \big|\partial_r(\max\{1,\rho\}^{\alpha-1+1/p})\big|
 \leq C\mathbf1_{\{\rho\geq1\}}\rho^{1/p}|V-U|.
\]
Since \eqref{eq:rough} gives $\rho(R,t)\leq C$, we integrate from $r$ to $R$
and apply H\"older's inequality with the measure $z^{d-1}\dd z$ to obtain
\begin{equation}\label{eq:moment-ray}
 \rho(r,t)^{\alpha-1+1/p}
 \leq C+C E_p(t)^{1/p}
      \left(\int_r^R z^{-(d-1)/(p-1)}\dd z\right)^{1-1/p}.
\end{equation}

In two dimensions the logarithmic bound in \eqref{eq:rough} gives
$\|r^2\rho^{2-2\alpha+p(\gamma-1)/2}\|_\infty\leq C$. By \eqref{eq:moment}
and Lemma~\ref{lem:energy-bd},
$E_p(t)\leq E_p(0)+C\int_0^tD(s)\dd s\leq C$.
Since $p>2$, the radial integral in \eqref{eq:moment-ray} is finite at $r=0$,
and hence $\rho\leq C$. In either dimension, once $\rho$ is
bounded above, \eqref{eq:mp-range} with $0<\varepsilon<1-1/p$ gives
$\rho^{1-1/p}/\mu'(\rho)\leq C$ for any $p>1$. Thus \eqref{eq:effective-def} yields
\begin{equation}\label{eq:gradient-from-moments}
 \|\nabla\rho\|_p^p
 =\int\rho\left(\frac{\rho^{1-1/p}}{\mu'(\rho)}\right)^p|V-U|^p\dd x
 \leq C\int\rho(|U|^p+|V|^p)\dd x .
\end{equation}
In the two-dimensional case at hand, $E_p(t)\leq C$ now gives the claimed $W^{1,p}$ bound.

In three dimensions, evaluating the radial integral in \eqref{eq:moment-ray}
and raising both sides to the $p$-th power give
$r^{3-p}\rho^{1-p(1-\alpha)}\leq C(1+E_p(t))$.
To bound the weight in \eqref{eq:moment}, we use $\gamma\leq6\alpha-3$
and $r\rho^{2\alpha-1}\leq C$ from \eqref{eq:rough}. On $\{\rho\geq1\}$ this gives
\begin{equation}\label{eq:pressure-factorization}
 \begin{aligned}
 r^2\rho^{2-2\alpha+p(\gamma-1)/2}
 &=\rho^{p(\gamma-6\alpha+3)/2}
   \big(r^{3-p}\rho^{1-p(1-\alpha)}\big)\big(r\rho^{2\alpha-1}\big)^{p-1}\\
 &\leq C r^{3-p}\rho^{1-p(1-\alpha)} .
 \end{aligned}
\end{equation}
On $\{\rho<1\}$ the weight is bounded by $R^2$. Thus \eqref{eq:moment} gives
$E_p'\leq C(1+E_p)D(t)$, so Gronwall's inequality and Lemma~\ref{lem:energy-bd} give
\[
 1+E_p(t)\leq(1+E_p(0))\exp\!\left(C\int_0^tD(s)\dd s\right)\leq C .
\]
It follows that $r^{3-p}\rho^{1-p(1-\alpha)}\leq C$, which gives
\eqref{eq:gain} since $(p-2)(3\alpha-2)>0$.
\end{proof}

\begin{lemma}[Lower velocity bounds and enclosed mass]\label{lem:inward}
Assume condition \textup{\ref{hyp:concave}} of Theorem~\ref{thm:main}. There exists $A>0$ such that
\[
 U(r,t),\ V(r,t)\geq-A\qquad (0\leq r\leq R,\ 0\leq t<T^*).
\]
If $d=3$, the enclosed mass $M(r,t)=\int_0^r\rho(z,t)z^2\dd z$ satisfies $M(r,t)\leq C r^3$ for all $0<r\leq R$ and $0\leq t<T^*$. The constants $A$ and $C$ depend only on the initial data, the domain and the constitutive laws.
\end{lemma}
\begin{proof}
Let $A>\max\{\|U_0\|_\infty,\|V_0\|_\infty\}$ be chosen below. Suppose $t_0$ is the first time that $\min_{0\leq r\leq R}U(r,t_0)=-A$. On $[0,t_0]$, \eqref{eq:V} implies
\[
 D_t(V+A)+\frac{P'(\rho)}{\mu'(\rho)}(V+A)
 =\frac{P'(\rho)}{\mu'(\rho)}(U+A)\geq0 .
\]
Since $V_0>-A$, comparison along the characteristics $r'(t)=U(r(t),t)$
gives $V\geq-A$ on $[0,t_0]$. Let $r_0$ be a point where $U(r_0,t_0)=-A$. Radial regularity and \eqref{eq:wall} imply $U(0,t)=U(R,t)=0$, so $0<r_0<R$. At $(r_0,t_0)$,
\[
 U_t\leq0,\qquad U_r=0,\qquad U_{rr}\geq0,\qquad
 \divg u=-(d-1)A/r_0 .
\]
Evaluating \eqref{eq:U} at this point and using $-\rho\mu''(\rho)/\mu'(\rho)\geq\delta$ from \eqref{eq:curvature}, we obtain, with $r=r_0$,
\begin{equation}\label{eq:min}
 U_t\geq \frac{(d-1)\mu'(\rho)A}{r^2}
     +\left(\frac{(d-1)\delta A}{r}-\frac{P'(\rho)}{\mu'(\rho)}\right)(V+A).
\end{equation}
In dimension two, \eqref{eq:sublinear-law} and Lemma~\ref{lem:first-moment} give $\sup_{r,t}rP'(\rho)/\mu'(\rho)\leq CR\sup_{r,t}\rho^{\gamma-\alpha}\leq C$. Choose $(d-1)\delta A>C$. Then \eqref{eq:min} implies $U_t(r_0,t_0)>0$, a contradiction. Thus $U,V\geq-A$ on $[0,T]$.

In dimension three we estimate the pressure coefficient in \eqref{eq:min} by comparing the masses of concentric balls. Denote the moment exponent in \eqref{eq:gain} by $p_0\in(2,3)$ and the corresponding density exponent by $\sigma$. Integrating \eqref{eq:continuity} over $B_r$ gives $M_t=-r^2\rho U$. Since $M_r=r^2\rho$ and $\mu'(\rho)\rho_r=\rho(V-U)$ by \eqref{eq:effective-def}, we have
\begin{equation}\label{eq:in-mass}
 M_t=-UM_r=\mu'(\rho)(M_{rr}-2M_r/r)-VM_r,\qquad
 M(r,t)\leq C r^{3-\sigma}.
\end{equation}
The upper bound in \eqref{eq:in-mass} follows by integrating \eqref{eq:gain}, since $\sigma<1/(2\alpha-1)<3$.

\begin{samepage}
To specify $A$ in \eqref{eq:min}, set
\[
 \overline M(r)=KL^{-\sigma}\left(\frac{2r^3}{3}-\frac{r^4}{4L}\right),
 \qquad A=\tfrac12c_*(2K)^{\alpha-1}L^{-1+\sigma(1-\alpha)},
\]
where $K>0$ and $0<L<\min\{1,R\}$ are to be chosen below.
\end{samepage}
For $r\leq L$ we have $\overline M(r)\geq(5K/12)L^{-\sigma}r^3$ and $M(r,0)\leq\|\rho_0\|_\infty r^3/3$. These inequalities and \eqref{eq:in-mass} at $r=L$ allow us to fix $K$ independently of $L$ and $T$ so that $M(r,0)\leq\overline M(r)$ and $M(L,t)\leq\overline M(L)$.

Suppose that $V\geq-A$ on $[0,R]\times[0,\tau]$ for some $0<\tau\leq T$.
We claim that $M\leq\overline M$ on $[0,L]\times[0,\tau]$.
Indeed, at a first contact from below with $\overline M+\varepsilon e^t$, $0<r<L$, $M_r=\overline M_r$, $M_{rr}\leq\overline M_{rr}$ and $M_t\geq\varepsilon e^t$. At that point \eqref{eq:sublinear-law} and \eqref{eq:in-mass} give
\begin{align*}
 \rho&=r^{-2}\overline M_r=KL^{-\sigma}(2-r/L)\leq 2KL^{-\sigma},&
 \overline M_{rr}-2\overline M_r/r&=-\overline M_r/(2L-r),\\
 \frac{\mu'(\rho)}{2L-r}&\geq\frac{c_*(2KL^{-\sigma})^{\alpha-1}}{2L}=A,&
 0<\varepsilon e^t\leq M_t
 &\leq \left(A-\frac{\mu'(\rho)}{2L-r}\right)\overline M_r\leq0 .
\end{align*}
This contradiction proves the claim upon passage to the limit $\varepsilon\downarrow0$.

Fix $t\in[0,\tau]$ and $0<r\leq R$. By the integral mean value theorem applied with measure $z^2\dd z$, there is a point $\xi\in[r/2,r]$ such that
\[
 \rho(\xi,t)=
 \frac{\int_{r/2}^r\rho(z,t)z^2\dd z}{\int_{r/2}^r z^2\dd z}
 \leq \frac{24M(r,t)}{7r^3}.
\]
By \eqref{eq:effective-def} and \eqref{eq:sublinear-law}, $|(\rho^\alpha)_r|\leq C\rho|V-U|$. Integrating from $\xi$ to $r$, using $z^{-2}\leq4r^{-2}$ on $[r/2,r]$, and applying H\"older's inequality give, for every $q>1$,
\begin{align}
 \rho(r,t)^\alpha
 &\leq C\left(\frac{M(r,t)}{r^3}\right)^\alpha+
        \frac{C}{r^2}\int_{r/2}^r\rho|V-U|z^2\dd z\notag\\
 &\leq C\left(\frac{M(r,t)}{r^3}\right)^\alpha+
  \frac{C}{r^2}M(r,t)^{1-1/q}
           \left(\int_0^R\rho|V-U|^q z^2\dd z\right)^{1/q}.\label{eq:in-annulus}
\end{align}
For $r\leq L$ take $q=p_0$ and use $M\leq C L^{-\sigma}r^3$ and Lemma~\ref{lem:first-moment}.
The identity $\sigma(\alpha-1+1/p_0)=3/p_0-1$ yields
\[
 \rho^\alpha\leq C L^{-\alpha\sigma}+C L^{-\sigma(1-1/p_0)}r^{1-3/p_0}
 =C L^{-\alpha\sigma}\big[1+(L/r)^{3/p_0-1}\big].
\]
Since $0<3/p_0-1<1/2$, we have
\begin{equation}\label{eq:shell}
 \rho(r,t)\leq C L^{-\sigma}(L/r)^{1/(2\alpha)}\qquad(0<r\leq L).
\end{equation}
The inner and outer bounds \eqref{eq:shell} and \eqref{eq:gain} give, respectively,
\[
 r\rho^{\gamma-\alpha}\leq
 \begin{cases}
 C L^{1-\sigma(\gamma-\alpha)}(r/L)^{(3\alpha-\gamma)/(2\alpha)},
       &0<r\leq L,\\
 C r^{1-\sigma(\gamma-\alpha)}
  \leq C(1+L^{1-\sigma(\gamma-\alpha)}),&L\leq r\leq R.
 \end{cases}
\]
The exponent $(3\alpha-\gamma)/(2\alpha)$ is positive because $\gamma\leq6\alpha-3<3\alpha$. Taking the supremum over the two radial intervals, substituting the definition of $A$, and applying \eqref{eq:sublinear-law}, we obtain for $0\leq t\leq\tau$
\begin{equation}\label{eq:in-small}
 \frac1A\sup_{0<r\leq R}\frac{r P'(\rho)}{\mu'(\rho)}
 \leq C\big(L^{1-\sigma(1-\alpha)}+L^{2-\sigma(\gamma+1-2\alpha)}\big).
\end{equation}
The exponents satisfy
\[
 1-\sigma(1-\alpha)>1-\sigma(2\alpha-1)>0,\qquad
 2-\sigma(\gamma+1-2\alpha)\geq2[1-\sigma(2\alpha-1)]>0.
\]
We now choose $L$ sufficiently small that $A>\max\{\|U_0\|_\infty,\|V_0\|_\infty\}$
and the right-hand side of \eqref{eq:in-small} is less than $2\delta$.
By the definition of $t_0$, we have $U\geq-A$ on $[0,t_0]$.
Since $V_0>-A$, it follows from \eqref{eq:V} that $V\geq-A$ on the same interval.
The mass comparison with $\tau=t_0$ therefore yields
$M\leq\overline M$ on $[0,L]\times[0,t_0]$, so
\eqref{eq:in-small} holds up to $t_0$. At $(r_0,t_0)$, \eqref{eq:min} now gives
$U_t(r_0,t_0)\geq 2\mu'(\rho)A/r_0^2>0$, contradicting $U_t(r_0,t_0)\leq0$.

Thus $U,V\geq-A$ on $[0,T]$.
Applying the mass comparison with $\tau=T$, we obtain
$M\leq\overline M$ on $[0,L]\times[0,T]$.
For $L\leq r\leq R$, we have $M(r,t)/r^3\leq M(R,0)/L^3$. Therefore
\begin{equation}\label{eq:in-mean}
 \sup_{0<r\leq R,\ 0\leq t\leq T} M(r,t)/r^3\leq C .
\end{equation}

\end{proof}

\subsection{Higher velocity moments and the effective velocity}

\begin{lemma}[Velocity moments and density gradient]\label{lem:concave-moments}
Under condition \textup{\ref{hyp:concave}} of Theorem~\ref{thm:main}, there exist $p>d$ and $C>0$, independent of $T<T^*$, such that
\[
 \sup_{0\leq t\leq T}\left(\int\rho(|U|^p+|V|^p)\dd x
                      +\|\rho(t)\|_{W^{1,p}}\right)\leq C .
\]
\end{lemma}
\begin{proof}
For $d=2$ the conclusion follows from Lemma~\ref{lem:first-moment}. We henceforth take $d=3$.

Denote the positive parts of $U$ and $V$ by $U_+$ and $V_+$. Let $2<\ell\leq4$ and $w(r)=r^{2-\ell}$. Multiplying \eqref{eq:momentum} by $w U_+^{\ell-1}e_r$ and integrating in space, we use \eqref{eq:continuity}, \eqref{eq:wall} and $D_t w=(2-\ell)r^{1-\ell}U$ to obtain
\begin{align}
 \frac1\ell\frac{\mathrm d}{\mathrm dt}\int\rho wU_+^\ell\dd x
 +\int S:\nabla(wU_+^{\ell-1}e_r)\dd x
 &=-\int wP_r U_+^{\ell-1}\dd x
 +\frac{2-\ell}{\ell}\int\rho r^{1-\ell}U_+^{\ell+1}\dd x .\label{eq:in-weighttest}
\end{align}
The last integral on the right has a nonpositive coefficient.
Since $U=O(r)$ as $r\to0$, we have $wU_+^{\ell-1}=O(r)$, so no boundary term arises at the origin.
On $\{U>0\}$, substituting the radial derivatives of $wU_+^{\ell-1}e_r$ into \eqref{eq:stress} gives
\begin{equation}\label{eq:weighted-stress}
\begin{aligned}
 \frac{S:\nabla(wU_+^{\ell-1}e_r)}{\mu w U_+^{\ell-2}}
 &=(\ell-1)aU_r^2+[(\ell+2)a-2\ell]U_r\frac Ur
      +2[1+(4-\ell)(a-1)]\frac{U^2}{r^2}\\
 &=\frac{2\ell-(\ell+2)a}{2}\left(U_r-\frac Ur\right)^2
   +(3a-2)\left(\frac{\ell}{2}U_r^2+\frac{6-\ell}{2}\frac{U^2}{r^2}\right).
\end{aligned}
\end{equation}
Since $a\leq1$ and $2<\ell\leq4$, we have $2\ell-(\ell+2)a\geq\ell-2>0$ and $\min\{\ell/2,(6-\ell)/2\}\geq1$. Multiplying \eqref{eq:weighted-stress} by $\mu w U_+^{\ell-2}$ and using $\nabla(wU_+^{\ell-1}e_r)=0$ almost everywhere on $\{U\leq0\}$, we obtain
\[
 \int S:\nabla(wU_+^{\ell-1}e_r)\dd x
 \geq c\int_{U>0} w\mu U_+^{\ell-2}\left(U_r^2+\frac{U^2}{r^2}\right)\dd x,
 \qquad c=3\inf_{s>0}a(s)-2>0.
\]

With $Z=|U|/\rho^{(\gamma-1)/2}$ and $\chi$ as in \eqref{eq:pressure-split}, we split the pressure term in \eqref{eq:in-weighttest} as follows.
\[
 -\int wP_rU_+^{\ell-1}\dd x
 =-\int_{U>0}wP_rU^{\ell-1}(1-\chi(Z))\dd x
   -\int_{U>0}wP_rU^{\ell-1}\chi(Z)\dd x
 =: I_1+I_2 .
\]
Since $U(0,t)=U(R,t)=0$ and $\rho>0$, $\chi(Z)$ vanishes near both endpoints.
Integrating by parts in $I_2$ and using $(r^2w)'=(4-\ell)rw$, we obtain
\begin{align*}
 I_2
 &=4\pi\int_0^R P\,\partial_r\big(r^2wU_+^{\ell-1}\chi(Z)\big)\dd r\\
 &=\int_{U>0}wPU^{\ell-2}\chi(Z)
   \left[(\ell-1)U_r+(4-\ell)\frac{U}{r}\right]\dd x
   +\int_{U>0}wPU^{\ell-1}\partial_r\chi(Z)\dd x .
\end{align*}
On $\{U>0\}$, differentiating $Z$ and using $P_r=\gamma P\rho_r/\rho$ give
\begin{align*}
 wPU^{\ell-1}\partial_r\chi(Z)
 &=wPU^{\ell-1}Z\chi'(Z)
   \left(\frac{U_r}{U}-\frac{\gamma-1}{2}\frac{\rho_r}{\rho}\right)\\
 &=wPU^{\ell-2}Z\chi'(Z)U_r
   -\frac{\gamma-1}{2\gamma}wP_rU^{\ell-1}Z\chi'(Z).
\end{align*}
We combine the term containing $P_r$ with $I_1$. Since $\chi=0$ on $[0,1]$
and $\chi=1$ on $[2,\infty)$, the terms containing $P_r$ vanish for $Z\geq2$
and those containing $P$ vanish for $Z\leq1$. Thus
\begin{align*}
 &-\int wP_r U_+^{\ell-1}\dd x\\
 &\quad=-\int_{0<U\leq2\rho^{(\gamma-1)/2}}
      wP_r U^{\ell-1}\left[1-\chi(Z)+\frac{\gamma-1}{2\gamma}Z\chi'(Z)\right]\dd x\\
 &\qquad+\int_{U\geq\rho^{(\gamma-1)/2}} wP U^{\ell-2}
      \left[\big((\ell-1)\chi(Z)+Z\chi'(Z)\big)U_r
                   +(4-\ell)\chi(Z)\frac{U}{r}\right]\dd x .
\end{align*}
Here both $\chi(Z)$ and $Z\chi'(Z)$ are bounded.

For the integral containing $P_r$, Young's inequality applied to $|P_r|U=(rP'|\rho_r|/\sqrt\mu)(\sqrt\mu\,U/r)$ gives
\[
 w|P_r|U^{\ell-1}\leq\varepsilon w\mu U^{\ell-2}\frac{U^2}{r^2}
     +C_\varepsilon\frac{wr^2(P')^2}{\mu}U^{\ell-2}|\rho_r|^2 .
\]
Using $U^{\ell-2}\leq C\rho^{(\ell-2)(\gamma-1)/2}$ on this region and \eqref{eq:sublinear-law}, we obtain
\[
\begin{aligned}
 \frac{wr^2(P')^2}{\mu}U^{\ell-2}|\rho_r|^2
 &=wr^2\frac{\rho P'}{\mu\mu'}U^{\ell-2}\,\frac{P'\mu'}{\rho}|\rho_r|^2\\
 &\leq C r^{4-\ell}\rho^{2-2\alpha+\ell(\gamma-1)/2}\,\frac{P'\mu'}{\rho}|\rho_r|^2 .
\end{aligned}
\]

For the integral containing $P$, Young's inequality gives
\[
 wP U^{\ell-2}\left(|U_r|+\frac Ur\right)
 \leq\varepsilon w\mu U^{\ell-2}\left(U_r^2+\frac{U^2}{r^2}\right)
       +C_\varepsilon w\frac{P^2}{\mu}U^{\ell-2}.
\]
Here $U\geq\rho^{(\gamma-1)/2}$ and $\ell\leq4$, so $U^{\ell-4}\leq\rho^{(\ell-4)(\gamma-1)/2}$. By \eqref{eq:sublinear-law},
\[
 w\frac{P^2}{\mu}U^{\ell-2}
 =wr^2\frac{P^2}{\mu^2}U^{\ell-4}\,\mu\frac{U^2}{r^2}
 \leq C r^{4-\ell}\rho^{2-2\alpha+\ell(\gamma-1)/2}\,\mu\frac{U^2}{r^2}.
\]
Integrating the two estimates and using \eqref{eq:relative-dissipation} and \eqref{eq:stress-coercive}, we obtain
\begin{equation}\label{eq:outward-pressure}
\begin{aligned}
 \left|\int wP_rU_+^{\ell-1}\dd x\right|
 &\leq \varepsilon\int_{U>0}w\mu U^{\ell-2}\left(U_r^2+\frac{U^2}{r^2}\right)\dd x\\
 &\quad+C_\varepsilon\big\|r^{4-\ell}\rho^{2-2\alpha+\ell(\gamma-1)/2}\big\|_\infty D(t).
\end{aligned}
\end{equation}
Taking $\varepsilon=c/2$ in \eqref{eq:outward-pressure}, we absorb the first
term on the right into the viscous term in \eqref{eq:in-weighttest}.
Dropping the nonpositive term and multiplying by $\ell$, we obtain
\begin{equation}\label{eq:weighted-u-moment}
 \frac{\mathrm d}{\mathrm dt}\int\rho wU_+^\ell\dd x
 +\frac{\ell c}{2}\int_{U>0}w\mu U_+^{\ell-2}
       \left(U_r^2+\frac{U^2}{r^2}\right)\dd x
 \leq C\big\|r^{4-\ell}\rho^{2-2\alpha+\ell(\gamma-1)/2}\big\|_\infty D(t).
\end{equation}

Testing \eqref{eq:V} with $\ell\rho V_+^{\ell-1}$ and using \eqref{eq:continuity} and Young's inequality, we obtain
\[
 \frac{\mathrm d}{\mathrm dt}\int\rho V_+^\ell\dd x
 +\int\frac{\rho P'}{\mu'}V_+^\ell\dd x\leq\int\frac{\rho P'}{\mu'}U_+^\ell\dd x
 \leq C\int_{U>0}w\mu U_+^{\ell-2}\frac{U^2}{r^2}\dd x ,
\]
since $r^\ell\rho P'/(\mu \mu')\leq C R^{\ell-2}r^2\rho^{\gamma+1-2\alpha}\leq C$ by \eqref{eq:rough}.
Adding $\eta$ times the inequality for $V_+$ to \eqref{eq:weighted-u-moment}
and choosing $\eta>0$ so that $C\eta\leq\ell c/4$, we obtain
\begin{align}
 &\frac{\mathrm d}{\mathrm dt}\int\rho(wU_+^\ell+\eta V_+^\ell)\dd x
 +\frac{\ell c}{4}\int_{U>0}w\mu U_+^{\ell-2}(U_r^2+U^2/r^2)\dd x
 \notag\\[-2pt]
 &\hspace{32mm}\leq C\big\|r^{4-\ell}\rho^{2-2\alpha+\ell(\gamma-1)/2}\big\|_\infty D(t).
 \label{eq:in-weight}
\end{align}
The initial integral is finite since $U_0=O(r)$ and $V_0\in L^\infty$.

Taking $q=2$ in \eqref{eq:in-annulus} and using \eqref{eq:in-mean} and Lemma~\ref{lem:energy-bd}, we obtain
\[
 \rho(r,t)^\alpha\leq C+C r^{-2}(r^3)^{1/2}\leq C r^{-1/2}\qquad(0<r\leq R).
\]
Take $\ell=5/2$ in \eqref{eq:in-weight}. On $\{\rho\geq1\}$, the weight satisfies
\[
 r^{3/2}\rho^{2-2\alpha+5(\gamma-1)/4}
 \leq C r^{\,3/2-[2-2\alpha+5(6\alpha-4)/4]/(2\alpha)}
 = C r^{3/(2\alpha)-5/4},\qquad \frac{3}{2\alpha}-\frac54>0 .
\]
On $\rho\leq1$ the weight is bounded by $R^{3/2}$.
Integrating \eqref{eq:in-weight} and using Lemma~\ref{lem:energy-bd} gives $\sup_{t\leq T}\int\rho(wU_+^{5/2}+\eta V_+^{5/2})\dd x\leq C$.
For any $2<\ell\leq4$, $w\geq R^{2-\ell}$ and the lower bounds in Lemma~\ref{lem:inward} imply
\begin{equation*}
 \int\rho(|U|^\ell+|V|^\ell)\dd x
 \leq C+C\int\rho(wU_+^\ell+\eta V_+^\ell)\dd x .
\end{equation*}
Thus \eqref{eq:in-annulus} with $q=5/2$ and \eqref{eq:in-mean} give
$\rho^\alpha\leq C(1+r^{-2+3(1-2/5)})=C(1+r^{-1/5})$.
On $\{\rho\geq1\}$, the weight at $\ell=3$ now satisfies
\[
 r\rho^{2-2\alpha+3(\gamma-1)/2}
 \leq C r^{\,1-[2-2\alpha+3(6\alpha-4)/2]/(5\alpha)}
 = C r^{(4-2\alpha)/(5\alpha)} .
\]
Choose $3<p<4$ sufficiently close to three that
$4-p-[2-2\alpha+p(6\alpha-4)/2]/(5\alpha)>0$.
With $\ell=p$, the pressure weight in \eqref{eq:in-weight} is bounded also at the origin. Integrating over $[0,T]$ and using $U,V\geq-A$, we obtain $\sup_{t\leq T}\int\rho(|U|^p+|V|^p)\dd x\leq C$. Using \eqref{eq:in-annulus} once more, now with $q=p>3$, yields
$\rho^\alpha\leq C(1+r^{1-3/p})\leq C$.

Since $\rho\leq C$ and $\alpha<1$, \eqref{eq:sublinear-law} gives
$\mu'(\rho)\geq c>0$. For this $p>3$, \eqref{eq:effective-def} yields
\[
 \|\nabla\rho\|_p^p
 \leq C\int\rho^p|V-U|^p\dd x
 \leq C\int\rho(|U|^p+|V|^p)\dd x\leq C .
\]
\end{proof}

\begin{corollary}[Pointwise bound for the effective velocity]\label{cor:concave-effective}
Under condition \textup{\ref{hyp:concave}} of Theorem~\ref{thm:main}, there exists $C>0$ such that
\[
 \|V(t)\|_\infty\leq C(1+t)\qquad(0\leq t<T^*).
\]
\end{corollary}
\begin{proof}
Lemma~\ref{lem:concave-moments} and $W^{1,p}(B_R)\hookrightarrow L^\infty(B_R)$ give $\rho\leq C$. Hence $0<P'/\mu'\leq C$ by \eqref{eq:sublinear-law}. Along any path $X'(s)=U(X(s),s)$, equation \eqref{eq:V} and the lower bounds in Lemma~\ref{lem:inward} give
\[
 \frac{\mathrm d}{\mathrm ds}V(X(s),s)
 =\frac{P'}{\mu'}(U-V)
 \leq\frac{P'}{\mu'}(U+A)\leq C\bigl(X'(s)+A\bigr).
\]
In the last inequality we used $U+A\geq0$.
Integrating from $0$ to $t$ and using $0\leq X(s)\leq R$, we obtain
\[
 -A\leq V(X(t),t)\leq V_0(X(0))+C\bigl(X(t)-X(0)+At\bigr)
 \leq \|V_0\|_\infty+C(R+At).
\]
\end{proof}

\section{Density and velocity estimates under condition (II)}\label{sec:condition-II}

Throughout this section we assume \textup{\ref{hyp:moment}}. We first obtain
a velocity moment of order $p>d$ and a $W^{1,p}$ bound for the density.
We then use the resulting modulus of continuity of $\rho$ to estimate $V$
on each finite time interval.

\subsection{A velocity moment of order greater than the dimension}\label{subsec:moment-above-dimension}

Set $\beta=\lim_{s\downarrow0}a(s)$. Given $\varepsilon>0$, choose
$s_\varepsilon\in(0,1)$ such that $\beta-\varepsilon\leq a(s)\leq\beta+\varepsilon$
for $0<s\leq s_\varepsilon$. Integrating $(\log\mu)'=a(s)/s$ from $s$ to
$s_\varepsilon$, we obtain
\[
 \left(\frac{s}{s_\varepsilon}\right)^{\beta+\varepsilon}
 \leq \frac{\mu(s)}{\mu(s_\varepsilon)}
 =\exp\!\left(-\int_s^{s_\varepsilon}\frac{a(z)}{z}\dd z\right)
 \leq \left(\frac{s}{s_\varepsilon}\right)^{\beta-\varepsilon}.
\]
Since $0<c\leq a(s)\leq C$ by \eqref{eq:ratio-bounds}, it follows from
$\mu'(s)=a(s)\mu(s)/s$ that
\begin{equation}\label{eq:viscosity-vacuum}
 c_\varepsilon s^{\beta-1+\varepsilon}\leq\mu'(s)\leq C_\varepsilon s^{\beta-1-\varepsilon}
 \qquad(0<s\leq1).
\end{equation}
Here we have adjusted the constants on $[s_\varepsilon,1]$, where $\mu'$
is positive and continuous.

If $\beta>1$, choose $0<\varepsilon<\beta-1$. The upper bound in
\eqref{eq:viscosity-vacuum} gives $\mu'(s)/s\leq C_\varepsilon s^{\beta-2-\varepsilon}$,
which is integrable at zero, contrary to \eqref{eq:potential}.
Thus $(d-1)/d<\beta\leq1$, and the lower bound in \eqref{eq:viscosity-vacuum}
gives $\mu'(s)\geq c_\varepsilon s^{\beta-1+\varepsilon}\geq c_\varepsilon s^\varepsilon$
on $(0,1]$. Together with \eqref{eq:large-density-law}, this proves \eqref{eq:mp-range}.

We next estimate the $p$-th moments of $U$ and $V$ for some $p>d$
and use these estimates to bound $\|\nabla\rho\|_p$.

\begin{lemma}[Velocity moments and density regularity]\label{lem:super-moment}
Assume condition \textup{\ref{hyp:moment}} of Theorem~\ref{thm:main}.
For every $p\in(d,4)$ sufficiently close to $d$, there exists $C>0$ such that
\begin{equation}\label{eq:super}
 \sup_{0\leq t<T^*}\left(\|\rho(t)\|_{W^{1,p}}
       +\int\rho(|U|^p+|V|^p)\dd x\right)\leq C .
\end{equation}
In particular, for $0\leq t<T^*$ and $0\leq r,z\leq R$,
\begin{equation}\label{eq:density-modulus}
 \|\rho(t)\|_\infty\leq C,\qquad
 |\rho(r,t)-\rho(z,t)|\leq C|r-z|^{1-d/p}.
\end{equation}
\end{lemma}
\begin{proof}
Suppose first that $d=2$. At order $2$, \eqref{eq:form-positive} reduces to
$a>1/2$, which holds by \eqref{eq:ratio-bounds}. By continuity and the
compactness of $I_a$, \eqref{eq:form-positive} holds for all $p>2$
sufficiently close to $2$. The logarithmic bound in \eqref{eq:rough} gives
$r^2\rho^{2-2\alpha+p(\gamma-1)/2}\leq C$. Hence \eqref{eq:moment} and
Lemma~\ref{lem:energy-bd} yield $E_p(t)\leq E_p(0)+C\int_0^t D(s)\dd s\leq C$.

We next consider $d=3$. We first claim that for every $q\in(2,3)$,
\[
 \sup_{0\leq t<T^*}\left(E_q(t)+\sup_{0<r\leq R}r^{\sigma_q}\rho(r,t)\right)
 \leq C_q,\qquad \sigma_q=\frac{3-q}{1-q(1-\alpha)}.
\]
By \eqref{eq:ratio-bounds}, \eqref{eq:form-positive} holds for every such $q$.
Moreover, $1-q(1-\alpha)\geq 3\alpha-2>0$.
Using $\mu'(\rho)\rho_r=\rho(V-U)$ and $\mu'(s)\geq c s^{\alpha-1}$ for $s\geq1$, we obtain
\[
 \big|\partial_r(\max\{1,\rho\}^{\alpha-1+1/q})\big|
 \leq C\rho^{1/q}|V-U|.
\]
Since $\rho(R,t)\leq C$ by \eqref{eq:rough}, integration from $r$ to $R$
and H\"older's inequality give
\begin{align*}
 \rho(r,t)^{\alpha-1+1/q}
 &\leq C+C\int_r^R \rho^{1/q}|V-U|\dd z\\
 &\leq C+C E_q(t)^{1/q}
       \left(\int_r^R z^{-2/(q-1)}\dd z\right)^{1-1/q}
 \leq C+C E_q(t)^{1/q}r^{-(3-q)/q}.
\end{align*}
Raising both sides to the $q$-th power and multiplying by $r^{3-q}$, we obtain
\[
 r^{3-q}\rho^{1-q(1-\alpha)}\leq C(1+E_q(t)).
\]
On $\{\rho\geq1\}$, using $\gamma\leq6\alpha-3$ and
$r\rho^{2\alpha-1}\leq C$ from \eqref{eq:rough}, we have
\[
 r^2\rho^{2-2\alpha+q(\gamma-1)/2}
 \leq (r\rho^{2\alpha-1})^{q-1}r^{3-q}\rho^{1-q(1-\alpha)}
 \leq C(1+E_q(t)).
\]
On $\{\rho<1\}$, the left-hand side is bounded by $R^2$. Thus
\eqref{eq:moment} yields $E_q'(t)\leq C(1+E_q(t))D(t)$.
Since $\int_0^t D(s)\dd s\leq C$ by Lemma~\ref{lem:energy-bd},
Gronwall's inequality gives $E_q(t)\leq C_q$. Consequently,
$r^{3-q}\rho^{1-q(1-\alpha)}\leq C_q$, which proves the claim.

Since \eqref{eq:form-positive} holds at order $3$ and $I_a$ is compact,
it also holds for all $p>3$ sufficiently close to $3$. Fix such a $p$.
Since $\sigma_q\to0$ as $q\uparrow3$, we choose $q_0\in(2,3)$
such that $\sigma_{q_0}(2-2\alpha+p(\gamma-1)/2)<2$.
The claim with $q=q_0$ gives
\[
 r^2\rho^{2-2\alpha+p(\gamma-1)/2}
 \leq C r^{2-\sigma_{q_0}(2-2\alpha+p(\gamma-1)/2)}\leq C.
\]
Thus \eqref{eq:moment} yields $E_p(t)\leq E_p(0)+C\int_0^t D(s)\dd s\leq C$.

In both dimensions, $\alpha-1+1/p>0$ for $p>d$ sufficiently close to $d$.
Integrating $\big|\partial_r(\max\{1,\rho\}^{\alpha-1+1/p})\big|\leq C\rho^{1/p}{|V-U|}$
from $r$ to $R$ and using H\"older's inequality with $p>d$, we obtain
\[
 \rho(r,t)^{\alpha-1+1/p}
 \leq C+C E_p(t)^{1/p}
 \left(\int_0^R z^{-(d-1)/(p-1)}\dd z\right)^{1-1/p}\leq C .
\]
Thus $\rho\leq C$, and \eqref{eq:mp-range} with $\varepsilon=1-1/p$ gives
$\mu'(\rho)\geq c\rho^{1-1/p}$. By \eqref{eq:effective-def},
\[
 \|\nabla\rho\|_p^p
 \leq C\int\rho|V-U|^p\dd x\leq C E_p(t)\leq C .
\]
This proves \eqref{eq:super}. Since $p>d$, \eqref{eq:density-modulus}
follows from Morrey's inequality.
\end{proof}

\subsection{A pointwise bound for the effective velocity}

\begin{lemma}[Effective velocity on a finite time interval]\label{lem:effective}
Under condition \textup{\ref{hyp:moment}} of Theorem~\ref{thm:main}, we have
\[
 \sup_{0\leq t\leq T}\|V(t)\|_\infty\leq Ce^{CT}
 \qquad(0<T<T^*).
\]
\end{lemma}
\begin{proof}
\emph{Velocity moments on a finite time interval.}
We shall prove that
\begin{equation}\label{eq:localhigh}
 \sup_{0\leq t\leq T}\int\rho(|U|^k+|V|^k)\dd x
 +\int_0^T\!\int \mu|U|^{k-2}|\nabla u|^2\dd x\dd t\leq C_k e^{C_kT}
\end{equation}
for every $k>d$ satisfying
\begin{equation}\label{eq:raydet}
 4(k-1)\beta[1+(d-1)(\beta-1)]>(d-1)k^2(\beta-1)^2 .
\end{equation}
By \eqref{eq:form-positive} with $q=k$, \eqref{eq:raydet} makes the quadratic form in $U_r$ and $U/r$ in \eqref{eq:form} positive definite at $a=\beta$. Its coefficients are continuous in $a$, and $a(\rho)\to\beta$ as $\rho\downarrow0$. Hence there exist $s_0,c_k>0$ such that, for $0<\rho\leq2s_0$,
\[
 S(\rho,u):\nabla(|u|^{k-2}u)\geq c_k \mu(\rho)|U|^{k-2}|\nabla u|^2 .
\]
To estimate the integral of the stress at densities above $s_0$, differentiate the radial fields $u$ and $|u|^{k-2}u$ to obtain
\begin{equation}\label{eq:radial-flux-form}
\begin{aligned}
 \nabla u:\nabla(|u|^{k-2}u)&=|U|^{k-2}\big[(k-1)U_r^2+(d-1)U^2/r^2\big],\\
 \divg u\,\divg(|u|^{k-2}u)-\nabla u:\nabla(|u|^{k-2}u)
 &=(d-1)r^{1-d}(r^{d-2}|U|^k)_r .
\end{aligned}
\end{equation}
We claim that the viscous term in the $k$-th velocity moment satisfies
\begin{equation}\label{eq:localized-stress}
 \int S(\rho,u):\nabla(|u|^{k-2}u)\dd x
 \geq c_k\int \mu(\rho)|U|^{k-2}|\nabla u|^2\dd x
      -C_k\int\rho|U|^k\dd x .
\end{equation}
To prove \eqref{eq:localized-stress}, fix a density upper bound $\rho^*>s_0$ from \eqref{eq:density-modulus}. Given $\varepsilon>0$, choose finitely many smooth cutoffs $\chi_1,\ldots,\chi_J$ on $[0,R]$, independent of time, with $\sum_{j=1}^J\chi_j^2=1$. At fixed $t$, let $s_j=\min_{\operatorname{supp}\chi_j}\rho(\cdot,t)$. By \eqref{eq:density-modulus} and uniform continuity of $\mu,\lambda$ on $[s_0,\rho^*]$, the supports may be chosen so that $\rho-s_j<s_0$ on each support and
\[
 |\mu(\rho)-\mu(s_j)|+|\lambda(\rho)-\lambda(s_j)|\leq\varepsilon
 \qquad\text{on }\operatorname{supp}\chi_j\text{ if }s_j\geq s_0 .
\]
If $s_j<s_0$, then $\rho<2s_0$ on the support. Multiplying the pointwise stress bound above by $\chi_j^2$ and integrating gives the dissipation in \eqref{eq:localized-stress} with weight $\chi_j^2$.

Suppose now that $s_j\geq s_0$. Add and subtract $S(s_j,u)$ in the localized stress integral. Using $Du=\nabla u$, $\mu(s_j)+\lambda(s_j)=s_j\mu'(s_j)$ and \eqref{eq:radial-flux-form}, we obtain
\begin{align*}
 &\int\chi_j^2 S(\rho,u):\nabla(|u|^{k-2}u)\dd x\\
 &\quad=s_j\mu'(s_j)\int\chi_j^2\nabla u:\nabla(|u|^{k-2}u)\dd x\\
 &\qquad+\int\chi_j^2[S(\rho,u)-S(s_j,u)]:\nabla(|u|^{k-2}u)\dd x
 -(d-1)\lambda(s_j)\int (\chi_j^2)'\frac{|U|^k}{r}\dd x .
\end{align*}
The last term follows by integrating $\chi_j^2\partial_r(r^{d-2}|U|^k)$ by parts in $r$, using $U(0,t)=U(R,t)=0$.

By the first identity in \eqref{eq:radial-flux-form}, the main term controls $s_j\mu'(s_j)\int\chi_j^2|U|^{k-2}|\nabla u|^2\dd x$. For the coefficient error, \eqref{eq:stress} gives $|S(\rho,u)-S(s_j,u)|\leq C_d\varepsilon|\nabla u|$. The chain rule therefore gives
\[
 \big|[S(\rho,u)-S(s_j,u)]:\nabla(|u|^{k-2}u)\big|
 \leq C_k\varepsilon |U|^{k-2}|\nabla u|^2
 \leq \tfrac14s_j\mu'(s_j)|U|^{k-2}|\nabla u|^2
\]
if $C_k\varepsilon\leq\tfrac14\min_{s_0\leq s\leq\rho^*}s\mu'(s)$. For the last integral, $(\chi_j^2)'=2\chi_j\chi_j'$, $|U|/r\leq|\nabla u|$ and Young's inequality give
\[
 (d-1)|\lambda(s_j)|\,|(\chi_j^2)'|\frac{|U|^k}{r}
 \leq \tfrac14s_j\mu'(s_j)\chi_j^2|U|^{k-2}|\nabla u|^2+C_k|\chi_j'|^2|U|^k .
\]
Here $C_k$ is uniform in $j,t$ because $|\lambda(s)|^2/(s\mu'(s))$ is bounded on $[s_0,\rho^*]$. At least half the main term remains. Since $\tfrac12s_j\mu'(s_j)\geq c\mu(\rho)$ on $s_0\leq\rho\leq\rho^*$, the localized bound is
\[
 \int\chi_j^2 S(\rho,u):\nabla(|u|^{k-2}u)\dd x
 \geq c_k\int\chi_j^2\mu(\rho)|U|^{k-2}|\nabla u|^2\dd x
       -C_k\int|\chi_j'|^2|U|^k\dd x .
\]
Summing over $j$ recovers the full dissipation since $\sum_{j=1}^J\chi_j^2=1$. The cutoff error occurs only where $s_j\geq s_0$, and hence $\rho\geq s_0$. Thus
\[
 \sum_{j:\,s_j\geq s_0}\int|\chi_j'|^2|U|^k\dd x
 \leq \frac1{s_0}\left\|\sum_{j=1}^J|\chi_j'|^2\right\|_\infty
       \int\rho|U|^k\dd x ,
\]
which proves \eqref{eq:localized-stress}.

To estimate the pressure terms in the velocity moments, take $\varepsilon=\gamma-1$ in \eqref{eq:mp-range}. For $0<s\leq1$, this gives $\mu'(s)\geq c s^{\gamma-1}$ and hence $\mu(s)=\int_0^s\mu'(z)\dd z\geq(c/\gamma)s^\gamma$. For $1\leq s\leq\rho^*$ the same bounds follow, with a smaller $c$, from the positivity and continuity of $\mu$ and $\mu'$. Thus
\[
 \frac{P(\rho)^2}{\mu(\rho)}\leq C\rho^\gamma\leq C(\rho^*)^{\gamma-1}\rho,
 \qquad \frac{P'(\rho)}{\mu'(\rho)}=\frac{\gamma\rho^{\gamma-1}}{\mu'(\rho)}\leq C .
\]
Multiply \eqref{eq:momentum} by $|u|^{k-2}u$ and \eqref{eq:V} by $k\rho|V|^{k-2}V$, respectively, and integrate in space. Using \eqref{eq:mass-test} for the time derivatives, \eqref{eq:wall} in the pressure integration by parts, and Young's inequality, we obtain
\begin{align*}
 \frac1k\frac{\mathrm d}{\mathrm dt}\int\rho|U|^k\dd x
      +\int S:\nabla(|u|^{k-2}u)\dd x
 &=\int P\divg(|u|^{k-2}u)\dd x\\
 &\leq\tfrac{c_k}2\int \mu|U|^{k-2}|\nabla u|^2\dd x
       +C_k\int \frac{P^2}{\mu}|U|^{k-2}\dd x,\\
 \frac{\mathrm d}{\mathrm dt}\int\rho|V|^k\dd x
      +\int\frac{\rho P'}{\mu'}|V|^k\dd x
 &\leq\int\frac{\rho P'}{\mu'}|U|^k\dd x\leq C\int\rho|U|^k\dd x .
\end{align*}
Using \eqref{eq:localized-stress}, $P^2/\mu\leq C\rho$ and $|U|^{k-2}\leq1+|U|^k$ in the sum of these inequalities, we obtain \eqref{eq:localhigh} by mass conservation and Gronwall's inequality.

\emph{Choice of exponents.}
To use \eqref{eq:localhigh} on a radial interval, we choose $k>d$ satisfying \eqref{eq:raydet} and exponents $b>\beta$, $\sigma>0$ such that
\begin{equation}\label{eq:raypowers}
 \sigma\leq\gamma-b,\qquad (k-1)\sigma+1-b\geq b,\qquad
 (k+2)\sigma\geq2b,\qquad 2-b\geq 2b/k .
\end{equation}
If $\beta=1$, \eqref{eq:raydet} holds for every $k>d$. Choose $1<b<\min\{2,(1+\gamma)/2\}$ and $\sigma=(\gamma-1)/2$. Then $\sigma<\gamma-b$, and the remaining inequalities in \eqref{eq:raypowers} hold for all sufficiently large $k$.

Suppose $\beta<1$. We seek $b\in(\beta,1)$ and take $\sigma=1-b$. The first and last inequalities in \eqref{eq:raypowers} follow from $\gamma>1$, $b<1$ and $k>2$. The middle two reduce to
\[
 b\leq\frac{k}{k+1},\qquad b\leq\frac{k+2}{k+4}.
\]
Since $(k+2)/(k+4)<k/(k+1)$ for $k>2$, it suffices to find $k>d$ satisfying \eqref{eq:raydet} with $\beta<(k+2)/(k+4)$.

If $\beta\leq(d+2)/(d+4)$, then \eqref{eq:raydet} is strict at $k=d$ by \eqref{eq:ratio-bounds} and \eqref{eq:form-positive}. Choose $k>d$ sufficiently close to $d$ that \eqref{eq:raydet} still holds. Then $\beta\leq(d+2)/(d+4)<(k+2)/(k+4)$.

If $(d+2)/(d+4)<\beta<1$, first take $k>d$ such that $\beta=(k+2)/(k+4)$. Since $d\leq3$, substitution gives
\begin{align*}
 &4(k-1)\beta[1+(d-1)(\beta-1)]-(d-1)k^2(1-\beta)^2\\
 &\qquad\geq 4(k-1)\beta(2\beta-1)-2k^2(1-\beta)^2
 =\frac{4k(k-2)(k+1)}{(k+4)^2}>0 .
\end{align*}
Increasing $k$ slightly preserves \eqref{eq:raydet} and gives $\beta<(k+2)/(k+4)$. In both cases, any $b\in(\beta,(k+2)/(k+4))$ with $\sigma=1-b$ satisfies \eqref{eq:raypowers}.

For either choice of exponents, apply \eqref{eq:viscosity-vacuum} with $\varepsilon=b-\beta$ and use \eqref{eq:mp-range}. The first inequality of \eqref{eq:raypowers} gives the last estimate in
\begin{equation}\label{eq:ray-law}
 \mu(s)\geq c_b s^b,\qquad \mu'(s)\geq c_b s^{b-1},\qquad
 P'(s)/\mu'(s)\leq C_b s^\sigma\qquad(0<s\leq\sup\rho).
\end{equation}

\emph{An energy estimate on the radial interval.}
To control $\int_0^T\|\rho^\sigma U\|_\infty\dd t$, we first prove that
\begin{equation}\label{eq:ray-dissipation}
 \int_0^T\!\int_0^R\rho^b(U_r^2+U^2/r^2)\dd r\dd t
 \leq Ce^{CT}\left(1+\sup_{0\leq t\leq T}\|V(t)\|_\infty^2\right).
\end{equation}

Multiplying \eqref{eq:radial-momentum} by $U$ and integrating over $(0,R)$ with respect to $\dd r$ as in \cite[Sect.~5]{czz}, we obtain
\begin{equation}\label{eq:ray-energy}
 \begin{aligned}
 &\tfrac12\frac{\mathrm d}{\mathrm dt}\int_0^R\rho U^2\dd r
 +\int_0^R \mu\left[aU_r^2+(d-1)(a-1)\frac{U_r U}{r}+\tfrac{d-1}{2}\frac{U^2}{r^2}\right]\dd r\\
 &\qquad=\int_0^R P U_r\dd r-\tfrac{d-1}{2}\int_0^R\frac{\rho VU^2}{r}\dd r .
 \end{aligned}
\end{equation}
Indeed, \eqref{eq:radial-continuity} gives
\[
 \rho U D_t U
 =\tfrac12\partial_t(\rho U^2)+\tfrac12\partial_r(\rho U^3)
   +\tfrac{d-1}{2r}\rho U^3 .
\]
After moving the cubic term to the right, its contribution and that of the last term in \eqref{eq:radial-momentum} are
\begin{align*}
 &-\tfrac{d-1}{2}\int_0^R(2\partial_r\mu+\rho U)\frac{U^2}{r}\dd r\\
 &\qquad=(d-1)\int_0^R\mu\left(\frac{UU_r}{r}-\frac{U^2}{2r^2}\right)\dd r
 -\tfrac{d-1}{2}\int_0^R\rho V\frac{U^2}{r}\dd r .
\end{align*}
Here \eqref{eq:effective-def} gives $2\partial_r\mu+\rho U=\partial_r\mu+\rho V$. The boundary terms in the integration by parts vanish since $U(R,t)=0$ and $U(r,t)=O(r)$ as $r\downarrow0$.

Since $1-1/d<\beta\leq1$ and $a(s)\to\beta$ as $s\downarrow0$, we may decrease $s_0$ so that $|a(s)-1|\leq 1/d$ for every $0<s\leq2s_0$. Hence, for $0<\rho\leq2s_0$, the quadratic form in \eqref{eq:ray-energy} satisfies
\begin{align*}
 &a(\rho)U_r^2+(d-1)(a(\rho)-1)\frac{U_r U}{r}+\frac{d-1}{2}\frac{U^2}{r^2}\\
 &\quad\geq\frac{d-1}{d}\left(U_r^2-\left|\frac{U_r U}{r}\right|+\frac d2\frac{U^2}{r^2}\right)
 \geq\frac{d-1}{2d}\left(U_r^2+(d-1)\frac{U^2}{r^2}\right).
\end{align*}
Choose the cutoffs as in the proof of \eqref{eq:localized-stress}, now taking $16\varepsilon\leq\min_{s_0\leq s\leq\rho^*}s\mu'(s)$. If $s_j\geq s_0$, evaluate the coefficients in \eqref{eq:ray-energy} at $s_j$. Using $\mu(s_j)+\lambda(s_j)=s_j\mu'(s_j)$, integrating $(U^2)_r$ by parts and applying Young's inequality, we obtain
\begin{align}
 &\int_0^R\chi_j^2\left[s_j\mu'(s_j)U_r^2
   +\tfrac{d-1}{2}\lambda(s_j)\frac{(U^2)_r}{r}
   +\tfrac{d-1}{2}\mu(s_j)\frac{U^2}{r^2}\right]\dd r\notag\\
 &\quad=s_j\mu'(s_j)\int_0^R\chi_j^2\left(U_r^2+\tfrac{d-1}{2}\frac{U^2}{r^2}\right)\dd r
   -(d-1)\lambda(s_j)\int_0^R\chi_j\chi_j'\frac{U^2}{r}\dd r\notag\\
 &\quad\geq s_j\mu'(s_j)\int_0^R\chi_j^2\left(U_r^2+\tfrac{d-1}{4}\frac{U^2}{r^2}\right)\dd r
   -\frac{(d-1)\lambda(s_j)^2}{s_j\mu'(s_j)}\int_0^R|\chi_j'|^2U^2\dd r .\label{eq:ray-frozen-lower}
\end{align}
On $\operatorname{supp}\chi_j$ with $s_j\geq s_0$, we have
$|\mu(\rho)-\mu(s_j)|+|\lambda(\rho)-\lambda(s_j)|\leq\varepsilon$.
Since $s\mu'(s)=\mu(s)+\lambda(s)$ and $d\leq3$, the difference between the two quadratic forms satisfies
\begin{align}
 &\left|[\rho\mu'(\rho)-s_j\mu'(s_j)]U_r^2
 +(d-1)[\lambda(\rho)-\lambda(s_j)]\frac{U_rU}{r}
 +\tfrac{d-1}{2}[\mu(\rho)-\mu(s_j)]\frac{U^2}{r^2}\right|\notag\\
 &\quad\leq\varepsilon\left(U_r^2+(d-1)\frac{|U_r U|}{r}+\tfrac{d-1}{2}\frac{U^2}{r^2}\right)
 \leq 2\varepsilon\left(U_r^2+\frac{U^2}{r^2}\right)
 \leq \frac{s_j\mu'(s_j)}8\left(U_r^2+\frac{U^2}{r^2}\right).\label{eq:ray-coefficient-error}
\end{align}
Combining the lower bound \eqref{eq:ray-frozen-lower} with the pointwise
error estimate \eqref{eq:ray-coefficient-error}, we obtain
\begin{align*}
 &\int_0^R\chi_j^2\mu\left[aU_r^2+(d-1)(a-1)\frac{U_rU}{r}+\tfrac{d-1}{2}\frac{U^2}{r^2}\right]\dd r\\
 &\quad\geq\frac{s_j\mu'(s_j)}8\int_0^R\chi_j^2(U_r^2+U^2/r^2)\dd r
 -\frac{(d-1)\lambda(s_j)^2}{s_j\mu'(s_j)}\int_0^R|\chi_j'|^2U^2\dd r\\
 &\quad\geq c\int_0^R\chi_j^2\rho^b(U_r^2+U^2/r^2)\dd r
 -C\int_0^R|\chi_j'|^2U^2\dd r .
\end{align*}
Here $\rho^b\leq(\rho^*)^b$, and $s\mu'(s)$ has a positive minimum and $|\lambda(s)|$ a finite maximum on $[s_0,\rho^*]$.
If $s_j<s_0$, then $\rho<2s_0$ on $\operatorname{supp}\chi_j$. The pointwise bound for this density range and $\mu(\rho)\geq c\rho^b$ give the same dissipation with no cutoff error.

Summing over $j$ and using $\sum_j\chi_j^2=1$, we obtain
\begin{equation}\label{eq:ray-viscous-lower}
\begin{aligned}
 &\int_0^R\mu\left[aU_r^2+(d-1)(a-1)\frac{U_rU}{r}+\tfrac{d-1}{2}\frac{U^2}{r^2}\right]\dd r\\
 &\quad\geq c\int_0^R\rho^b(U_r^2+U^2/r^2)\dd r
 -C\sum_{j:\,s_j\geq s_0}\int_0^R|\chi_j'|^2U^2\dd r .
\end{aligned}
\end{equation}
On each support with $s_j\geq s_0$, we have $\rho\geq s_0$ and hence $U^2\leq 1+s_0^{-b}\rho^b|U|^k$. Thus
\[
 \sum_{j:\,s_j\geq s_0}\int_0^R|\chi_j'|^2U^2\dd r
 \leq\left\|\sum_{j=1}^J|\chi_j'|^2\right\|_\infty
 \int_{\{r\in(0,R):\,\rho(r,t)\geq s_0\}} U^2\dd r
 \leq C\int_0^R(1+\rho^b|U|^k)\dd r .
\]
By \eqref{eq:density-modulus} and \eqref{eq:raypowers}, $\rho\leq C$,
$2\gamma>b$ and $2-b\geq 2b/k$. Young's inequality gives
\[
\begin{aligned}
 &\left|\int_0^R P U_r\dd r\right|
 +\frac{d-1}{2}\left|\int_0^R\frac{\rho VU^2}{r}\dd r\right|\\
 &\quad\leq \frac c2\int_0^R\rho^b\left(U_r^2+\frac{U^2}{r^2}\right)\dd r
      +C\int_0^R\left(\rho^{2\gamma-b}+|V|^2\rho^{2-b}U^2\right)\dd r\\
 &\quad\leq \frac c2\int_0^R\rho^b\left(U_r^2+\frac{U^2}{r^2}\right)\dd r
      +C\int_0^R\left[1+|V|^2(\rho^b|U|^k)^{2/k}\right]\dd r\\
 &\quad\leq \frac c2\int_0^R\rho^b\left(U_r^2+\frac{U^2}{r^2}\right)\dd r
      +C(1+\|V(t)\|_\infty^2)\int_0^R(1+\rho^b|U|^k)\dd r ,
\end{aligned}
\]
where $c$ is the constant in \eqref{eq:ray-viscous-lower}. Substituting these bounds into
\eqref{eq:ray-energy} and absorbing the term with coefficient $c/2$, we obtain
\begin{equation}\label{eq:ray-differential}
 \tfrac12\frac{\mathrm d}{\mathrm dt}\int_0^R\rho U^2\dd r
 +\tfrac c2\int_0^R\rho^b\bigl(U_r^2+\tfrac{U^2}{r^2}\bigr)\dd r
 \leq C(1+\|V(t)\|_\infty^2)\int_0^R(1+\rho^b|U|^k)\dd r .
\end{equation}
Since $|\nabla u|^2\geq(d-1)U^2/r^2$, $\rho^b\leq C\mu(\rho)$ and
$r^{d-3}\geq\min\{1,R^{-1}\}$, \eqref{eq:localhigh} gives
\begin{equation}\label{eq:ray-moment}
 \int_0^T\!\int_0^R\rho^b|U|^k\dd r\dd t
 \leq C\int_0^T\!\int_0^R\mu(\rho)|U|^k r^{d-3}\dd r\dd t\leq Ce^{CT}.
\end{equation}
Integrating \eqref{eq:ray-differential} over $(0,T)$ and applying \eqref{eq:ray-moment} proves \eqref{eq:ray-dissipation}.

\emph{Pointwise estimate for the effective velocity.}
By \eqref{eq:effective-def} and \eqref{eq:ray-law}, $|\rho_r|\leq C\rho^{2-b}(|V|+|U|)$. Differentiating $\rho^{k\sigma}|U|^k$ in $r$ and using $(k-1)\sigma+1-b\geq b$ and $(k+2)\sigma/2\geq b$ from \eqref{eq:raypowers}, we obtain
\begin{align*}
 \big|\partial_r(\rho^{k\sigma}|U|^k)\big|
 &\leq C\bigl(\|V(t)\|_\infty+\|\rho^\sigma U\|_\infty\bigr)\rho^b|U|^k\\
 &\quad+C\|\rho^\sigma U\|_\infty^{(k-2)/2}\rho^b|U|^{k/2}|U_r|.
\end{align*}
Since $U(R,t)=0$, integration from $r$ to $R$ and Young's inequality give
\begin{align*}
 \|\rho^\sigma U\|_\infty
 &\leq C\left(\|V(t)\|_\infty\int_0^R\rho^b|U|^k\dd r\right)^{1/k}
     +C\left(\int_0^R\rho^b|U|^k\dd r\right)^{1/(k-1)}\\
 &\quad+C\left(\int_0^R\rho^b|U|^{k/2}|U_r|\dd r\right)^{2/(k+2)} .
\end{align*}
By Cauchy--Schwarz in space and time, \eqref{eq:ray-moment} and \eqref{eq:ray-dissipation} give
\[
 \int_0^T\!\int_0^R\rho^b|U|^{k/2}|U_r|\dd r\dd t
 \leq Ce^{CT}\left(1+\sup_{0\leq t\leq T}\|V(t)\|_\infty\right).
\]
Integrating the estimate for $\|\rho^\sigma U\|_\infty$ in time and applying H\"older's inequality, we thus obtain, since $1/k<2/(k+2)$,
\[
 \int_0^T\|\rho^\sigma U\|_\infty\dd t
 \leq Ce^{CT}\left[1+\left(\sup_{0\leq t\leq T}\|V(t)\|_\infty\right)^{2/(k+2)}\right].
\]
Along each radial particle path, \eqref{eq:V} and \eqref{eq:ray-law} give $D_t|V|\leq(P'/\mu')|U|\leq C\|\rho^\sigma U\|_\infty$ almost everywhere. Integration along these paths gives
\[
 \sup_{0\leq t\leq T}\|V(t)\|_\infty
 \leq \|V_0\|_\infty+C\int_0^T\|\rho^\sigma U\|_\infty\dd t
 \leq Ce^{CT}+\tfrac12\sup_{0\leq t\leq T}\|V(t)\|_\infty ,
\]
where the last inequality follows from Young's inequality and $2/(k+2)<1$. This proves the lemma.
\end{proof}

\section{Uniform upper and lower bounds for the density}\label{sec:density}

We collect the estimates used below. Under \textup{\ref{hyp:concave}} they follow from Lemma~\ref{lem:concave-moments} and Corollary~\ref{cor:concave-effective}, and under \textup{\ref{hyp:moment}} from Lemmas~\ref{lem:super-moment} and~\ref{lem:effective}. More precisely, for some $p>d$,
\begin{equation}\label{eq:common-input}
 \begin{aligned}
 \sup_{0\leq t<T^*}\left(\|\rho(t)\|_{W^{1,p}}+
              \int\rho(|U|^p+|V|^p)\dd x\right)&\leq C,\\
 \sup_{0\leq t\leq T}\|V(t)\|_\infty&\leq Ce^{CT}
              \qquad(0<T<T^*).
 \end{aligned}
\end{equation}
We first prove a lower bound on each finite time interval and then use the energy dissipation to make it uniform in time.

\subsection{Comparison of the mass between two radii}

\begin{lemma}[Lower bound for the density]\label{lem:lower}
Under the assumptions of Theorem~\ref{thm:main}, for each $0<T<T^*$ there
exists a constant $c_T>0$, depending only on $T$ and the data, such that
\[
 \rho(r,t)\geq c_T\qquad(0\leq r\leq R,\ 0\leq t\leq T).
\]
\end{lemma}
\begin{proof}
Fix $0<T<T^*$. By \eqref{eq:common-input} and the embedding
$W^{1,p}\hookrightarrow L^\infty$, we have $\rho\leq\rho^*$ and
$|V|\leq C_T:=Ce^{CT}$ on $[0,T]$, where $\rho^*$ is independent of $T$.

In the volume coordinate $y=r^d/d$, let $L=R^d/d$ and $M(y,t)=\int_0^y\rho(s,t)\dd s$. Integrating \eqref{eq:radial-continuity} over $(0,r)$ with respect to $s^{d-1}\dd s$ gives $M_t=-r^{d-1}\rho U$. Substituting $\rho U=\rho V-\mu'(\rho)\rho_r$ from \eqref{eq:effective-def} and using $\partial_r=r^{d-1}\partial_y$, we obtain
\begin{equation}\label{eq:volmass}
 \begin{aligned}
 M_y&=\rho,\qquad M_t=\mu'(M_y)(d\,y)^{2-2/d}M_{yy}-(d\,y)^{1-1/d}VM_y,\\
 M(0,t)&=0,\qquad M(L,t)=L\bar\rho .
 \end{aligned}
\end{equation}
It suffices to construct $\omega\in C^1([0,L])\cap C^2((0,L))$ with $\omega(0)=0$ and $\omega'(0)>0$ such that
\begin{equation}\label{eq:twomass}
 M(y_2,t)-M(y_1,t)\geq\omega(y_2-y_1)
 \qquad (0\leq y_1\leq y_2\leq L,\ 0\leq t\leq T).
\end{equation}
Indeed, fix $t\in[0,T]$ and $0\leq y<L$. Taking $y_1=y$ and $y_2=y+z$ in \eqref{eq:twomass} gives
\[
 \rho(y,t)=\lim_{z\downarrow0}\frac1z\int_y^{y+z}\rho(s,t)\dd s
 \geq\lim_{z\downarrow0}\frac{\omega(z)}{z}=\omega'(0).
\]
At $y=L$ the same bound follows by taking $y_1=L-z$ and $y_2=L$.

Take $B=1+2\rho^* C_T/\bar\rho$ and define $\omega(0)=0$ and $\omega'$ by
\[
 \int_{\omega'(z)}^{\frac12\min\rho_0}\frac{\mu'(s)}{s}\dd s
 =B\bigl[R-(d\,z)^{1/d}\bigr]\qquad(0\leq z\leq L).
\]

Under condition \textup{\ref{hyp:concave}}, $\mu'(s)/s\geq c_1s^{\alpha-2}$ on $(0,1)$
with $\alpha<1$, so $\int_0^1\frac{\mu'(s)}{s}\dd s=\infty$.
Under condition \textup{\ref{hyp:moment}}, this holds by assumption.
Since $\mu'>0$, the integral defining $\omega'(z)$ therefore increases continuously
from zero to infinity as its lower limit decreases from $\tfrac12\min\rho_0$ to zero.
Thus $0<\omega'(0)\leq\omega'(z)\leq\tfrac12\min\rho_0$.
Differentiating in $z$ gives
\begin{equation}\label{eq:massbarrier}
 \mu'(\omega'(z))(d\,z)^{1-1/d}\omega''(z)=B\omega'(z)>0
 \qquad(0<z<L).
\end{equation}

At $t=0$, the bound $\omega'\leq\tfrac12\min\rho_0$ gives
\[
 M(y_2,0)-M(y_1,0)=\int_{y_1}^{y_2}\rho(s,0)\dd s
 \geq (y_2-y_1)\min\rho_0\geq\omega(y_2-y_1).
\]
Suppose \eqref{eq:twomass} fails. Let $(y_1^*,y_2^*,t^*)$ be a point where $M(y_2,t)-M(y_1,t)-\omega(y_2-y_1)$ attains its negative minimum over $0\leq y_1\leq y_2\leq L$, $0\leq t\leq T$. At $t=0$ the difference is nonnegative by the preceding estimate. On the diagonal $y_1=y_2$ the difference is zero. Hence $t^*>0$ and $z^*=y_2^*-y_1^*>0$. Keeping the two endpoints fixed and taking the left time derivative at the minimum gives
\begin{equation}\label{eq:contact-time}
 M_t(y_2^*,t^*)-M_t(y_1^*,t^*)\leq0 .
\end{equation}
If $y_2^*<L$, then $M(y_2,t^*)-\omega(y_2-y_1^*)$ has a local minimum at $y_2=y_2^*$. Hence
\[
 M_y(y_2^*,t^*)=\omega'(z^*),\qquad M_{yy}(y_2^*,t^*)\geq\omega''(z^*).
\]
Similarly, if $y_1^*>0$, then $-M(y_1,t^*)-\omega(y_2^*-y_1)$ has a local minimum at $y_1=y_1^*$, so
\[
 M_y(y_1^*,t^*)=\omega'(z^*),\qquad -M_{yy}(y_1^*,t^*)\geq\omega''(z^*).
\]

Suppose $0<y_1^*<y_2^*<L$. Subtracting \eqref{eq:volmass} at $y_1^*$ from the same equation at $y_2^*$, we use the derivative bounds at the minimum and $|V|\leq C_T$ to obtain
\begin{align*}
 &M_t(y_2^*,t^*)-M_t(y_1^*,t^*)\\
 &\quad=\mu'(\omega'(z^*))\left[(d\,y)^{2-2/d}M_{yy}(y,t^*)\right]_{y_1^*}^{y_2^*}
       -\omega'(z^*)\left[(d\,y)^{1-1/d}V(y,t^*)\right]_{y_1^*}^{y_2^*}\\
 &\quad\geq\mu'(\omega'(z^*))\omega''(z^*)\bigl[(d\,y_2^*)^{2-2/d}+(d\,y_1^*)^{2-2/d}\bigr]
       -C_T\omega'(z^*)\bigl[(d\,y_2^*)^{1-1/d}+(d\,y_1^*)^{1-1/d}\bigr]\\
 &\quad\geq\mu'(\omega'(z^*))\omega''(z^*)(d\,y_2^*)^{2-2/d}
       -2C_T\omega'(z^*)(d\,y_2^*)^{1-1/d}\\
 &\quad=(d\,y_2^*)^{1-1/d}\omega'(z^*)\left[B\left(\frac{y_2^*}{z^*}\right)^{1-1/d}-2C_T\right]
       \geq(d\,y_2^*)^{1-1/d}\omega'(z^*)(B-2C_T)>0 .
\end{align*}
The last line follows from \eqref{eq:massbarrier}, $z^*\leq y_2^*$ and $B=1+2\rho^* C_T/\bar\rho\geq1+2C_T$, since $\rho^*\geq\bar\rho$. If $y_1^*=0$ and $y_2^*<L$, then $M_t(0,t^*)=0$ and $z^*=y_2^*$. Applying \eqref{eq:volmass} at $y_2^*$ alone gives
\begin{align*}
 M_t(y_2^*,t^*)-M_t(0,t^*)
 &\geq \mu'(\omega'(z^*))\omega''(z^*)(d\,y_2^*)^{2-2/d}
       -C_T\omega'(z^*)(d\,y_2^*)^{1-1/d}\\
 &=(d\,y_2^*)^{1-1/d}\omega'(z^*)(B-C_T)>0 .
\end{align*}
If $y_2^*=L$, then $M(L,t^*)=L\bar\rho$ and the negative minimum gives
\[
 L\bar\rho-M(y_1^*,t^*)<\omega(z^*)
 =\int_0^{z^*}\omega'(s)\dd s
 \leq\tfrac12 z^*\min\rho_0\leq\tfrac12 L\bar\rho .
\]
Thus $\tfrac12 L\bar\rho<M(y_1^*,t^*)\leq\rho^* y_1^*$, which rules out $y_1^*=0$ and gives
\[
 (y_1^*/z^*)^{1-1/d}\geq (y_1^*/L)^{1-1/d}\geq y_1^*/L>\bar\rho/(2\rho^*).
\]
Since $0<y_1^*<L$, we use the derivative bounds at $y_1^*$ in \eqref{eq:volmass}. With $M_t(L,t^*)=0$ and \eqref{eq:massbarrier}, we obtain
\[
 M_t(L,t^*)-M_t(y_1^*,t^*)
 \geq(d\,y_1^*)^{1-1/d}\omega'(z^*)
 \left[B\left(\frac{y_1^*}{z^*}\right)^{1-1/d}-C_T\right]>0 .
\]
Each case contradicts \eqref{eq:contact-time}.
This proves \eqref{eq:twomass} and hence the lemma with $c_T=\omega'(0)>0$.
\end{proof}

\subsection{Bounds independent of time}

\begin{proposition}[Uniform density and velocity estimates]\label{prop:common-bounds}
For either class of shear viscosities in Theorem~\ref{thm:main}, there exist $p>d$ and $\rho_*,\rho^*,C>0$, independent of $T<T^*$, such that
\begin{equation}\label{eq:global-density}
 \begin{aligned}
 \rho_*\leq\rho(r,t)&\leq\rho^* &&(0\leq r\leq R,\ 0\leq t\leq T),\\
 \|u(t)\|_p+\|\nabla\rho(t)\|_p&\leq C &&(0\leq t\leq T).
 \end{aligned}
\end{equation}
\end{proposition}
\begin{proof}
Fix $p>d$ as in \eqref{eq:common-input}. By the same estimate and the Sobolev embedding, $\rho\leq\rho^*$ and $\|\nabla\rho\|_p\leq C$. To obtain a lower bound independent of time, we first estimate the oscillation of $\rho$ when $D(t)$ is small. Set $\ell=(\gamma+1)/2>1$. By \eqref{eq:mp-range} with $\varepsilon=1$ and the uniform upper bound for $\rho$, we have $\mu'(\rho)\geq c\rho$. The density term in \eqref{eq:relative-dissipation} thus gives
\[
 \sup_{t\leq T}\|\rho(t)^\ell\|_{W^{1,p}}\leq C,\qquad
 \|\nabla\rho^\ell\|_2^2=\ell^2\int\rho^{\gamma-1}|\nabla\rho|^2\dd x\leq C D(t).
\]
Let $\overline{\rho^\ell}=|B_R|^{-1}\int\rho^\ell\dd x$ and $\vartheta=2(p-d)/(dp+2(p-d))$. Applying the Gagliardo--Nirenberg and Poincar\'e inequalities to $\rho^\ell-\overline{\rho^\ell}$ and using the preceding estimates, we obtain
\begin{equation}\label{eq:uniform-interp}
 \begin{aligned}
 \max\rho^\ell-\min\rho^\ell
 &\leq 2\|\rho^\ell-\overline{\rho^\ell}\|_\infty\\
 &\leq C\|\rho^\ell-\overline{\rho^\ell}\|_2^\vartheta
          \|\nabla\rho^\ell\|_p^{1-\vartheta}
 \leq C\|\nabla\rho^\ell\|_2^\vartheta
 \leq C D(t)^{\vartheta/2}.
 \end{aligned}
\end{equation}
Since $\min\rho\leq\bar\rho\leq\max\rho$ and $(z-w)^\ell\leq z^\ell-w^\ell$ for $z\geq w\geq0$, \eqref{eq:uniform-interp} gives
\begin{equation}\label{eq:small-D}
 \|\rho(t)-\bar\rho\|_\infty^\ell
 \leq(\max\rho-\min\rho)^\ell
 \leq\max\rho^\ell-\min\rho^\ell\leq C D(t)^{\vartheta/2}.
\end{equation}

For $0<t\leq T$, Lemma~\ref{lem:energy-bd} gives
$\int_0^t D(\tau)\dd \tau\leq C$. Hence there exists $s\in[0,t]$ such that
$D(s)\leq C/t$. For $t$ sufficiently large, \eqref{eq:small-D} then gives
$\rho(\cdot,s)\geq\bar\rho/2$. At time $s$, $\mu(\rho)$ consequently has a positive lower bound depending only on the data. Define the physical relative energy by $\mathcal F(t)=\int[\tfrac12\rho|u|^2+\Pi(\rho)]\dd x$. On the interval $[0,\rho^*]$, the ratio $\Pi(z)/(z-\bar\rho)^2$ extends to a strictly positive continuous function at $z=\bar\rho$. Poincar\'e's inequality for $u(\cdot,s)$ with boundary condition \eqref{eq:wall}, the stress estimate \eqref{eq:stress-coercive}, and \eqref{eq:small-D} imply
\[
 \mathcal F(s)\leq C\int\mu(\rho(s))|\nabla u(s)|^2\dd x
                 +C\|\rho(s)-\bar\rho\|_\infty^2
              \leq C\big(t^{-1}+t^{-\vartheta/\ell}\big).
\]
By the physical energy identity \eqref{eq:physical-energy}, $\mathcal F(t)\leq\mathcal F(s)$ since $s\leq t$. Applying the Gagliardo--Nirenberg inequality to $\rho(t)-\bar\rho$ and using $\|\nabla\rho(t)\|_p\leq C$, we obtain
\[
 \|\rho(t)-\bar\rho\|_\infty\leq C\|\rho(t)-\bar\rho\|_2^\vartheta
 \leq C\mathcal F(s)^{\vartheta/2}
 \leq C\big(t^{-1}+t^{-\vartheta/\ell}\big)^{\vartheta/2}.
\]

Choose $T_1>0$ depending only on the data so that $\rho\geq\bar\rho/2$
for $T_1\leq t\leq T$. On $[0,\min\{T,T_1\}]$, \eqref{eq:common-input} gives
$|V|\leq Ce^{CT_1}$. Using this bound in the proof of Lemma~\ref{lem:lower}
gives $\rho\geq c_{T_1}>0$ on the same interval. Hence
$\rho\geq\rho_*:=\min\{c_{T_1},\bar\rho/2\}$ for all $T<T^*$.
Finally, $\|u(t)\|_p^p\leq\rho_*^{-1}\int\rho|U|^p\dd x\leq C$ by \eqref{eq:common-input}.
\end{proof}

\section{Global existence and exponential decay}\label{sec:continue}

\begin{proof}[Proof of Theorem~\ref{thm:main}]
Fix $0<T<T^*$. By Proposition~\ref{prop:common-bounds}, there are constants
$\rho_*,\rho^*,C>0$ and an exponent $p>d$ such that
\[
 \rho_*\leq\rho\leq\rho^*,\qquad
 \sup_{0\leq t\leq T}\big(\|u(t)\|_p+\|\nabla\rho(t)\|_p\big)\leq C .
\]
We use these bounds throughout the proof. The constants in the decay estimates
are independent of $T$.

\emph{Decay of the relative energy.}
Let $\mathcal E$ denote the sum of the relative energy and the BD entropy,
\[
 \mathcal E(t)=\int\left[\tfrac12\rho(U^2+V^2)+2\Pi(\rho)\right]\dd x .
\]
On $[\rho_*,\rho^*]$, $\Pi(\rho)$ is comparable to $|\rho-\bar\rho|^2$ and
$\mu'(\rho)/\rho$ is bounded above and away from zero. Hence
\eqref{eq:effective-def} gives
\[
 c\big(\|u\|_2^2+\|\rho-\bar\rho\|_{H^1}^2\big)
 \leq\mathcal E(t)\leq C\big(\|u\|_2^2+\|\rho-\bar\rho\|_{H^1}^2\big).
\]
Since $u$ has zero trace and $\rho-\bar\rho$ has zero mean, Poincar\'e's
inequality, \eqref{eq:relative-dissipation} and \eqref{eq:stress-coercive}
yield $\mathcal E(t)\leq C(\|\nabla u\|_2^2+\|\nabla\rho\|_2^2)\leq C D(t)$.
It follows from \eqref{eq:energy} that $\mathcal E(t)\leq \mathcal E(0)e^{-\kappa t}$
for some $\kappa>0$. Integrating the same identity over $[t,T]$, we obtain
\begin{equation}\label{eq:energy-decay}
 \|u(t)\|_2^2+\|\rho(t)-\bar\rho\|_{H^1}^2+
 \int_t^T(\|\nabla u\|_2^2+\|\nabla\rho\|_2^2)\dd s
 \leq C\mathcal E(0)e^{-\kappa t}.
\end{equation}

\emph{Decay of the velocity gradient.}
Write $\dot u=u_t+u\cdot\nabla u$. For a radial velocity,
$Du=\nabla u$ and $\nabla\divg u=\Delta u$. Expanding the stress in
\eqref{eq:momentum} and using $\mu+\lambda=\rho\mu'$ therefore gives
\begin{equation}\label{eq:elliptic-u}
 \dot u=\mu'(\rho)\Delta u+
 \frac{\mu'(\rho)}{\rho}(\nabla u)\nabla\rho
 +\mu''(\rho)\divg u\,\nabla\rho-\frac{P'(\rho)}{\rho}\nabla\rho .
\end{equation}
Since $p>d$, \eqref{eq:global-density}, interpolation and Young's inequality give, for any $\varepsilon>0$,
\begin{equation}\label{eq:lower-order-u}
 \begin{aligned}
 (\|u\|_p+\|\nabla\rho\|_p)\|\nabla u\|_{2p/(p-2)}
 &\leq C\|\nabla u\|_{2p/(p-2)}\\
 &\leq C\|u\|_2^{\frac{p-d}{2p}}\|u\|_{H^2}^{\frac{p+d}{2p}}\\
 &\leq C\|u\|_2^{\frac{p-d}{2p}}\|\Delta u\|_2^{\frac{p+d}{2p}}\\
 &\leq \varepsilon\|\Delta u\|_2+C_\varepsilon\|u\|_2.
 \end{aligned}
\end{equation}

Taking the $L^2$ inner product of \eqref{eq:elliptic-u} with $-\Delta u$
and using $u_t=0$ on $\partial B_R$, we have
\[
 \tfrac12\frac{\mathrm d}{\mathrm dt}\|\nabla u\|_2^2+
 \int\mu'(\rho)|\Delta u|^2\dd x
 \leq C\|\Delta u\|_2\big[(\|u\|_p+\|\nabla\rho\|_p)
                       \|\nabla u\|_{2p/(p-2)}+\|\nabla\rho\|_2\big].
\]
Since $\min_{[\rho_*,\rho^*]}\mu'>0$, \eqref{eq:lower-order-u} and Young's
inequality imply
\begin{equation}\label{eq:continuation-H1}
 \frac{\mathrm d}{\mathrm dt}\|\nabla u\|_2^2+c\|u\|_{H^2}^2
 \leq C(\|u\|_2^2+\|\nabla\rho\|_2^2).
\end{equation}
Estimating first $\dot u$ and then $\Delta u$ in \eqref{eq:elliptic-u},
we also obtain from \eqref{eq:lower-order-u} that
\begin{equation}\label{eq:elliptic-acceleration}
 \begin{aligned}
 \|\sqrt{\rho}\,\dot u\|_2^2
    &\leq C(\|u\|_{H^2}^2+\|\nabla\rho\|_2^2),\\
 \|u\|_{H^2}
    &\leq C(\|\sqrt{\rho}\,\dot u\|_2+\|u\|_2+\|\nabla\rho\|_2).
 \end{aligned}
\end{equation}

The right-hand side of \eqref{eq:continuation-H1} is at most $Ce^{-\kappa t}$
by \eqref{eq:energy-decay}. For $1\leq t\leq T$, the same estimate gives
an $s\in[t-1,t]$ such that
\[
 \|\nabla u(s)\|_2^2
 \leq \int_{t-1}^t\|\nabla u(\tau)\|_2^2\dd \tau\leq Ce^{-\kappa(t-1)} .
\]
Integration of \eqref{eq:continuation-H1} from $s$ to $t$ yields
$\|\nabla u(t)\|_2^2\leq Ce^{-\kappa t}$. For $0\leq t<1$ we integrate
from $0$ and use $\nabla u_0\in L^2$. A further integration over $[t,T]$
gives $\int_t^T\|u\|_{H^2}^2\dd \tau\leq Ce^{-\kappa t}$.
The first inequality in \eqref{eq:elliptic-acceleration} and
\eqref{eq:energy-decay} now yield
\begin{equation}\label{eq:H2-integrated}
 \|\nabla u(t)\|_2^2+\int_t^T\big(\|u\|_{H^2}^2+
                  \|\sqrt{\rho}\,\dot u\|_2^2\big)\dd \tau
 \leq C e^{-\kappa t}\qquad(0\leq t\leq T).
\end{equation}

\emph{Decay of the velocity in $H^2$.}
To close the $H^2$ estimate, we need pointwise decay of $\|\sqrt{\rho}\,\dot u\|_2$ in
\eqref{eq:elliptic-acceleration}. Put $F=S(\rho,u)-P(\rho)I$, so that
$\rho\dot u=\divg F$. By $D_t\rho=-\rho\divg u$,
\begin{equation}\label{eq:acceleration-momentum}
 \begin{aligned}
 \rho D_t\dot u
 &=D_t(\divg F)+(\divg u)\divg F\\
 &=\divg\!\big[D_tF+(\divg u)F-F(\nabla u)^{\mathsf T}\big]\\
 &=\divg\!\big[S(\rho,\dot u)+E\big],
 \end{aligned}
\end{equation}
where
\[
 \begin{aligned}
 E={}&D_tS(\rho,u)-S(\rho,\dot u)
       +(\divg u)S(\rho,u)-S(\rho,u)(\nabla u)^{\mathsf T}\\
     &+(\rho P'-P)(\divg u)I+P(\nabla u)^{\mathsf T}.
 \end{aligned}
\]
To estimate the first difference, observe that
\[
 \partial_j\dot u_i-D_t(\partial_j u_i)
   =\sum_{k=1}^d(\partial_k u_i)(\partial_j u_k)
   =[(\nabla u)^2]_{ij}.
\]
The matrix $\nabla u$ is symmetric and $\operatorname{tr}((\nabla u)^2)
=|\nabla u|^2$. Taking the symmetric part and the trace in this identity
gives $D_t(Du)=D\dot u-(\nabla u)^2$ and
$D_t(\divg u)=\divg\dot u-|\nabla u|^2$. Thus
\[
 D_t S(\rho,u)-S(\rho,\dot u)
 =-\rho(\divg u)\big[\mu'Du+\lambda'(\divg u)I\big]
    -\mu(\nabla u)^2-\lambda|\nabla u|^2I.
\]
All the coefficients are bounded on $[\rho_*,\rho^*]$. Since
$|\divg u|\leq\sqrt d\,|\nabla u|$ and $|S(\rho,u)|\leq C|\nabla u|$,
the viscous terms in $E$ are bounded by $C|\nabla u|^2$. The two pressure
terms are bounded by $C|\nabla u|$. Consequently,
\[
 |E|\leq C\big(|\nabla u|+|\nabla u|^2\big).
\]
The no-slip condition gives $\dot u=0$ on $\partial B_R$. Testing
\eqref{eq:acceleration-momentum} by $\dot u$ and using \eqref{eq:continuity},
we obtain
\[
 \tfrac12\frac{\mathrm d}{\mathrm dt}\|\sqrt{\rho}\,\dot u\|_2^2
   +\int S(\rho,\dot u):\nabla\dot u\dd x
 =-\int E:\nabla\dot u\dd x .
\]
Since $\dot u$ is radial, \eqref{eq:stress-coercive} applies. Set
$Y(t)=\|\sqrt{\rho}\,\dot u\|_2^2$. Young's inequality and
$H^2(B_R)\hookrightarrow W^{1,4}(B_R)$ give
\begin{align}
 Y'(t)+c\|\nabla\dot u\|_2^2
 &\leq C(\|\nabla u\|_2^2+\|\nabla u\|_4^4)\notag\\
 &\leq CY(t)^2+Ce^{-\kappa t} .
 \label{eq:acceleration-energy}
\end{align}
Here the last inequality follows from \eqref{eq:elliptic-acceleration},
\eqref{eq:energy-decay} and \eqref{eq:H2-integrated}.

For $1\leq t\leq T$, choose $s\in[t-1,t]$ so that
$Y(s)\leq\int_{t-1}^tY(\tau)\dd \tau\leq Ce^{-\kappa(t-1)}$
by \eqref{eq:H2-integrated}. For $0\leq t<1$, take $s=0$ and use
\eqref{eq:compatibility} to bound $Y(0)$. In either case,
$\int_s^t Y(\tau)\dd \tau\leq C$. Applying Gronwall's inequality to
\eqref{eq:acceleration-energy} on $[s,t]$, we find
\[
 Y(t)\leq
 \left(Y(s)+C\int_s^t e^{-\kappa \tau}\dd \tau\right)
 \exp\!\left(C\int_s^t Y(\tau)\dd \tau\right)\leq Ce^{-\kappa t}.
\]
Integrating \eqref{eq:acceleration-energy} over $[t,T]$ now gives
\[
 c\int_t^T\|\nabla\dot u\|_2^2\dd \tau
 \leq Y(t)+C\int_t^T\big(e^{-2\kappa \tau}+e^{-\kappa \tau}\big)\dd \tau
 \leq Ce^{-\kappa t}.
\]
Returning to \eqref{eq:elliptic-acceleration}, we conclude that
\begin{equation}\label{eq:H2-final}
 \|u(t)\|_{H^2}^2+\|(\sqrt{\rho}\,\dot u)(t)\|_2^2+
 \int_t^T\|\nabla\dot u\|_2^2\dd \tau\leq C e^{-\kappa t}.
\end{equation}

\emph{Decay of the density gradient.}
The coefficient $P'(\rho)/\mu'(\rho)$ in \eqref{eq:V} lies between two
positive constants $c_1$ and $C_1$. Integrating along the radial
trajectories $X'(s)=U(X(s),s)$ gives
\begin{equation}\label{eq:final-v}
 \|V(t)\|_\infty\leq e^{-c_1t}\|V_0\|_\infty
  +C_1\int_0^t e^{-c_1(t-s)}\|u(s)\|_\infty\dd s\leq Ce^{-\omega t},
 \qquad 0<\omega<\min\{c_1,\kappa/2\}.
\end{equation}
The last inequality follows from \eqref{eq:H2-final} and the embedding
$H^2(B_R)\hookrightarrow L^\infty(B_R)$. Hence
\eqref{eq:effective-def} yields
\[
 \|\nabla\rho(t)\|_\infty\leq
 \|\rho/\mu'(\rho)\|_\infty\big(\|V(t)\|_\infty+\|u(t)\|_\infty\big)
 \leq Ce^{-\omega t}.
\]
Since $\bar\rho$ is the spatial mean, $\|\rho(t)-\bar\rho\|_\infty
\leq 2R\|\nabla\rho(t)\|_\infty$. This proves \eqref{eq:conclusion}
on the interval of classical existence.

\emph{Higher-order estimates and continuation.}
Suppose that $T^*<\infty$. The bounds $\rho_*\leq\rho\leq\rho^*$ give a
positive lower bound for $\mu'(\rho)$ in \eqref{eq:elliptic-u} and bounds
for all derivatives of the viscosity coefficients. With \eqref{eq:H2-final}
and the bound for $\|\nabla\rho\|_\infty$, the argument of
Huang--Meng--Zhang~\cite[Proposition~3.20]{hmz} gives
\begin{equation}\label{eq:finite-high}
 \begin{aligned}
 &\sup_{0\leq t\leq T}\big(\|\rho\|_{H^3}+\|\rho_t\|_{H^2}+\|\rho_{tt}\|_2
                  +\|u\|_{H^3}+\|u_t\|_{H^1}\big)\\
 &\qquad+\int_0^T\big(\|\rho_{tt}\|_{H^1}^2+\|u\|_{H^4}^2
                  +\|u_t\|_{H^2}^2+\|u_{tt}\|_2^2\big)\dd t\leq C_{T^*}.
 \end{aligned}
\end{equation}
For $0<\tau<T$, a time cutoff supported away from zero and equal to one
on $[\tau,T]$ gives the positive-time estimates for $u_t$ and $u_{tt}$
as in \cite[Lemma~3.1]{hmz}. The elliptic estimate for
\eqref{eq:elliptic-u} then gives the corresponding $H^4$ bound for $u$, so
\begin{equation}\label{eq:positive-time-high}
 \sup_{\tau\leq t\leq T}\big(\|u\|_{H^4}+\|u_t\|_{H^2}+\|u_{tt}\|_2\big)
       +\int_\tau^T\|u_{tt}\|_{H^1}^2\dd t\leq C_{\tau,T^*}.
\end{equation}
The constants in these two estimates are independent of $T<T^*$.
The continuity argument of Huang--Meng--Zhang~\cite[Sect.~3.7]{hmz}
now gives strong $H^3$ limits of $\rho(t)$ and $u(t)$ as $t\uparrow T^*$,
and Lemma~\ref{lem:local} applied to these compatible limiting data
extends the solution beyond $T^*$, contrary to maximality.
\end{proof}

\appendix
\section{Derivation of the radial velocity equations}\label{app:radial-velocities}

\begin{lemma}
Let $(\rho,U)$ be a classical solution of
\eqref{eq:radial-continuity}--\eqref{eq:radial-momentum} with $\rho>0$.
If $V$ is defined by \eqref{eq:effective-def}, then $V$ and $U$ satisfy
\eqref{eq:V} and \eqref{eq:U}, respectively, for $0<r<R$.
\end{lemma}
\begin{proof}
We first prove \eqref{eq:V}. By \eqref{eq:effective-def},
\begin{equation}\label{eq:app-split}
 \rho D_t V=\rho D_t U+\rho D_t\!\left(\frac{\partial_r\mu(\rho)}{\rho}\right).
\end{equation}
Since $\divg u=U_r+(d-1)U/r$, the momentum equation \eqref{eq:radial-momentum} gives
\begin{equation}\label{eq:app-momentum}
 \rho D_t U+\partial_r P(\rho)
 =\partial_r\!\big(\rho\mu'(\rho)\divg u\big)
   -(d-1)\frac{U}{r}\,\partial_r\mu(\rho).
\end{equation}
By \eqref{eq:radial-continuity}, $D_t\rho=-\rho\divg u$. Using
$D_t=\partial_t+U\partial_r$ on radial functions, we compute
\begin{equation}\label{eq:app-correction}
 \begin{aligned}
 \rho D_t\!\left(\frac{\partial_r\mu(\rho)}{\rho}\right)
 &=D_t\partial_r\mu(\rho)-\frac{\partial_r\mu(\rho)}{\rho}D_t\rho\\
 &=\partial_r\!\big(\mu'(\rho)D_t\rho\big)
   -U_r\partial_r\mu(\rho)+(\divg u)\partial_r\mu(\rho)\\
 &=-\partial_r\!\big(\rho\mu'(\rho)\divg u\big)
   +(d-1)\frac{U}{r}\,\partial_r\mu(\rho).
 \end{aligned}
\end{equation}
Adding \eqref{eq:app-momentum} and \eqref{eq:app-correction} and using
\eqref{eq:app-split}, we obtain $\rho D_tV+\partial_r P(\rho)=0$. Hence
\[
 D_t V=-\frac{P'(\rho)\rho_r}{\rho}
       =\frac{P'(\rho)}{\mu'(\rho)}(U-V),
\]
as claimed in \eqref{eq:V}.

We next prove \eqref{eq:U}. Expanding the radial derivative in
\eqref{eq:app-momentum} and collecting the terms containing $\rho_r$ gives
\begin{align*}
 D_t U
 &=\mu'(\rho)\partial_r\divg u
   +\frac{\rho_r}{\rho}\left[(\mu'(\rho)+\rho\mu''(\rho))\divg u
                -(d-1)\frac{U}{r}\mu'(\rho)-P'(\rho)\right]\\
 &=\mu'(\rho)\partial_r\divg u
   +\frac{\rho_r}{\rho}\left[\mu'(\rho)U_r+\rho\mu''(\rho)\divg u-P'(\rho)\right].
\end{align*}
Substituting $\partial_r\divg u=U_{rr}+(d-1)U_r/r-(d-1)U/r^2$
and $\mu'(\rho)\rho_r/\rho=V-U$ yields
\[
 D_t U=\mu'(\rho)\left(U_{rr}+\frac{d-1}{r}U_r-\frac{d-1}{r^2}U\right)
 +(V-U)\left[U_r+\frac{\rho\mu''(\rho)}{\mu'(\rho)}\divg u
                 -\frac{P'(\rho)}{\mu'(\rho)}\right],
\]
which proves \eqref{eq:U}.
\end{proof}

\section*{Acknowledgments}
X.~Huang is partially supported by the Chinese Academy of Sciences
Project for Young Scientists in Basic Research (Grant No.~YSBR-031)
and the National Natural Science Foundation of China (Grant No.~12494542).

\medskip
\noindent\textbf{AI assistance.}
Generative AI contributed substantially to the development of the
main proofs in this paper. In particular, it played a key role in
deriving the weighted estimate for the positive part of the radial
velocity in Lemma~\ref{lem:concave-moments} and in developing the
comparison argument for the mass of spherical shells in
Lemma~\ref{lem:lower}. The authors also used AI to explore proof
strategies, check calculations, review the literature, and draft
and revise the manuscript. They take full responsibility for the
mathematics and the final text.

\end{document}